\documentclass[11pt]{article}

\usepackage{setspace}
\usepackage[margin=1in]{geometry}

\usepackage[english]{babel}
\usepackage{tikz}

\usepackage[numbers,square,comma]{natbib}

\if@usehyper
\RequirePackage[colorlinks=false,allbordercolors={1 1 1}]{hyperref}
\fi

\usepackage{mdframed}
\usepackage{amsmath}
\usepackage{graphicx}
\usepackage{amssymb}
\usepackage{mathtools}
\usepackage{amsthm}
\usepackage[colorlinks=true, allcolors=blue]{hyperref}
\usepackage{url} 
\usepackage{subfiles} 
\usepackage{amsfonts}
\usepackage{amsthm}
\usepackage{subcaption}
\usepackage[section]{placeins}
\usepackage{bbm} 
\usepackage{enumitem}
\setlist{nosep}  

\usepackage{textcomp} 

\usepackage{algorithm}
\usepackage{algpseudocode}
\usepackage[T1]{fontenc}
\usepackage{newtxtext}   
\usepackage{newtxmath} 

\usepackage{bm}  

\usepackage{mathtools}
\DeclarePairedDelimiterX{\norm}[1]{\lVert}{\rVert}{#1}

\newtheorem{theorem}{Theorem}[section]
\newtheorem{lemma}[theorem]{Lemma}
\newtheorem{definition}[theorem]{Definition}
\newtheorem{remark}[theorem]{Remark}
\newtheorem{corollary}[theorem]{Corollary}
\newtheorem{proposition}[theorem]{Proposition}

\newcommand{\bd}{\boldsymbol}
\usepackage{caption}

\DeclareMathOperator*{\argmax}{arg\,max}

\usepackage{xcolor}

\definecolor{green}{rgb}{0.0, 0.5, 0.0}

\definecolor{darkgreen}{RGB}{0,100,0}

\usepackage{placeins}
\usepackage{chngcntr}
\counterwithin{figure}{section} 
\counterwithin{table}{section}

\usepackage[normalem]{ulem}

\usepackage{dsfont}  

\newcounter{assumption}[section]
\renewcommand{\theassumption}{A.\arabic{assumption}} 

\newcommand{\assumption}[1]{\refstepcounter{assumption}\item[(\theassumption)]\label{#1}}

\usepackage[normalem]{ulem} 
\usepackage{hyperref}

\usepackage{booktabs}
\usepackage{multirow}

\usepackage{authblk}
\title{Linear Quasi-Shrinkage with Decision Variables for High-Dimensional Optimization with Linear Constraints}
\date{}
 \author[]{Naqi Huang}
 \author[]{Nestor Parolya}
 \author[]{Theresia van Essen}
 \affil[]{Delft Institute of Applied Mathematics, Delft University of Technology\\ Mekelweg 4, 2628 CD Delft, The Netherlands}

\newcommand{\bA}{\mathbf{A}_m}
\newcommand{\bP}{\mathbf{P}_m}
\newcommand{\bx}{\mathbf{x}}
\newcommand{\by}{\mathbf{y}_m}
\newcommand{\bby}{\overline{\mathbf{y}}_m}
\newcommand{\bv}{\mathbf{v}_m}
\newcommand{\bU}{\mathbf{U}_m}
\newcommand{\bI}{\mathbf{I}_m}

\newcommand{\bbA}{\bar{\mathbf{A}}_m}
\newcommand{\tbA}{\tilde{\mathbf{A}}^k_m}
\newcommand{\bS}{\boldsymbol\Sigma_m}
\newcommand{\bE}{\mathbf{E}_m}
\newcommand{\dotprod}[2]{\left\langle#1,\, #2\right\rangle}

\usepackage{tikz}
\usepackage{float}
\usetikzlibrary{calc}
\usetikzlibrary{arrows.meta, positioning, fit}
\AtBeginDocument{\let\cite\citet}

\begin{document}
\maketitle

\begin{abstract}
In high-dimensional optimization, parameters are often only known through a limited number of samples. We propose a linear quasi-shrinkage method for optimization problems with a large number of linear constraints that incorporates decision variables by minimizing the squared Euclidean distance between the estimated and true left-hand sides of the constraints. We derive oracle shrinkage coefficients, construct data-driven estimators and establish convergence rates assuming independence between the decision variables and the noise. Computational results obtained using a heuristic cross-fitting procedure show for continuous and integer problems a lower ratio of violated constraints and lower magnitude of constraint violation than the nominal method and the shrinkage method for matrix estimation when the ratio of the numbers of constraints and variables is small. These improvements often accompany larger deviations from the true optimal objective value, reflecting a trade-off between objective performance and constraint violation. For binary problems, the benefits are less consistent.

\end{abstract}

\section{Introduction}
Optimization problems with linear constraints arise in a wide range of data-driven applications, as many real-world problems can be naturally modeled or approximated using linear constraints. In practice, the parameters appearing in these constraints are often not known exactly and must be inferred from data subject to measurement noise, estimation error or implementation uncertainty. Such challenges are particularly noticeable in high-dimensional settings, where the number of constraints or decision variables is large, while only limited data is available for parameter estimation (see, e.g., \cite{xu2016statistical}).

This work focuses on optimization problems under uncertainty in the small-data, large-scale regime, where only a small
number of observations are available relative to the
problem dimensions. This regime may arise in numerous applications characterized by highly detailed decision-making, time-varying environments, and low-precision estimates, including recommendation systems and emergency response planning (see, e.g., \cite{xu2016statistical, gupta2021small}). In these settings, naive plug-in approaches that replace unknown parameters with their empirical estimates may lead to unstable solutions and significant constraint violations.

A broad range of methodologies has been developed to address optimization problems under uncertainty, including robust optimization, stochastic optimization, and distributionally robust optimization. Robust optimization protects against worst-case realizations of uncertain parameters by optimizing over predefined uncertainty sets (see, e.g., \cite{ben2000robust, bertsimas2004price, xu2012distributional}), while stochastic and chance-constrained approaches rely on probabilistic descriptions of uncertainty to control expected performance or violation probabilities (see, e.g., \cite{dantzig1955linear, charnes1959chance,  ben2009safe, shapiro2021lectures}). Distributionally robust optimization combines elements of both frameworks by optimizing over ambiguity sets of probability distributions (see, e.g., \cite{delage2010distributionally, duchi2021statistics, rahimian2022distributionally, gao2023distributionally}). Although these approaches have demonstrated strong theoretical and practical performance, many data-driven variants introduce exogenous tuning parameters, such as uncertainty set radii or ambiguity set sizes, whose calibration can be challenging when data is scarce. Statistical methods for calibrating such sets
have been developed by
\cite{bertsimas2018data, duchi2021statistics, hong2021learning} and \cite{he2026higher}. In particular, \cite{bertsimas2018data} construct data-driven uncertainty sets using statistical hypothesis tests, while \cite{hong2021learning} combine uncertainty-set learning with a data-splitting validation step to obtain finite-sample feasibility guarantees.

Linear shrinkage estimation has been widely studied in
high-dimensional settings, particularly for covariance
matrix estimation (see, e.g.,
\cite{ledoit2003improved, ledoit2004well}). For high-dimensional mean vectors, \cite{bodnar2019optimal}
derive optimal linear shrinkage coefficients and construct
consistent estimators of these coefficients under an asymptotic
regime in which the dimension and sample size grow proportionally. Shrinkage-based estimation has also been investigated in
stochastic optimization (see, e.g.,
\cite{davarnia2017estimation, gupta2022data}). In particular, \cite{gupta2022data} develop a shrinkage-based data-pooling method that can improve performance across stochastic optimization problems when each problem has limited observations. Motivated by the challenges of optimization under uncertainty, a data-driven shrinkage-based estimator for the parameter matrix has recently been explored in \cite{huang2026linear} as an alternative means of handling uncertainty in high-dimensional optimization problems. The resulting approach uses data-driven shrinkage
coefficients that require no external tuning and
preserves the linear structure of the constraints. In numerical experiments, this estimator shows improvements in small-data, high-dimensional regimes, and its asymptotic behavior is analyzed using tools from random matrix theory.

However, the linear quasi-shrinkage method (LQS) considered in \cite{huang2026linear} is designed independently of the decision variables. In optimization problems, the impact of the estimation error is inherently decision-dependent: different decisions emphasize uncertainty in different directions, and constraint violations depend on how estimation errors interact with the chosen decision. As a result, estimators that achieve a low matrix estimation error do not necessarily lead to good optimization decisions. The distinction between estimation accuracy and downstream
optimization performance has also been recognized in the
predict-then-optimize literature (see, e.g.,
\cite{elmachtoub2022smart, el2023generalization}). Given those concerns, in this paper, we study a linear shrinkage method that explicitly incorporates the effect of decision variables in high-dimensional optimization problems with linear constraints. We propose Linear Quasi-Shrinkage with Decisions (LQSD), a method that accounts for the interaction between estimation errors and the decision vector. We construct data-driven estimators for the shrinkage coefficients and establish their asymptotic properties in the small-data, large-scale regime. To implement the proposed estimators when the values of the decision variables are determined based on noisy observations, we develop a heuristic cross-fitting procedure. We evaluate the resulting LQSD method through numerical
experiments. Numerical results indicate that, for continuous and integer problems, the LQSD method generally achieves a lower ratio of violated constraints and a lower magnitude of constraint violation than the LQS and nominal methods when the ratio of the number of constraints and the number of variables is small. These improvements are often accompanied by larger deviations from the true optimal objective value, reflecting a trade-off between the achieved objective value and constraint violation. For binary problems, the benefits of the LQSD method over the LQS method are less consistent.

The contributions of this paper can be summarized as follows:
\begin{enumerate}
    \item For high-dimensional optimization problems with a large number of linear constraints under uncertainty, we introduce a linear shrinkage framework that takes into account the decision variables.
    \item We derive oracle shrinkage coefficients that account for the decision variables and establish their convergence rates when the number of constraints is large.
    \item We construct data-driven estimators for the shrinkage coefficients and analyze the asymptotic behavior of the proposed estimators in the small-data, large-scale regime.
    \item Through numerical experiments, we demonstrate the potential of the proposed LQSD method to reduce constraint violations in small-data, high-dimensional settings.
\end{enumerate}

The structure of this paper is as follows. We propose the LQSD method and present the estimation procedure in Section \ref{Sec:Linear Shrinkage with decision variables}. The procedure adopted to solve the resulting optimization problem for the LQSD method is described in Section \ref{sec:solving}. Computational results and conclusions are presented in Section \ref{Sec:Simulation} and Section \ref{Sec:Conclusion}, respectively.

\section{Linear quasi-shrinkage with decision variables}\label{Sec:Linear Shrinkage with decision variables}

We address the same general optimization problem as in \cite{huang2026linear}:
\begin{equation}\label{true model}
    \max \{f(\mathbf{x}): \mathbf{A}_m\mathbf{x} \leq \mathbf{b}, \mathbf{x} \in \mathbf{X}\},
\end{equation}
where $\mathbf{A}_m \in M_{m\times p}(\mathbb{R})$, $\mathbf{X} \subseteq \mathbb{R}^p$ and $\mathbf{b} \in \mathbb{R}^m$. The function $f(\mathbf{x})$ is the objective function to be optimized over $\mathbf{x}$, and we impose no restriction on the form of the objective function $f$. We assume that the parameter matrix $\mathbf{A}_m$ is known only through $n > 1$ noisy samples, denoted by $\tilde{\mathbf{A}}_m^k$ for $k=1, 2, \dots, n$ ($n > 1$), and modeled as
\begin{equation}
   \tilde{\mathbf{A}}_m^k = \mathbf{A}_m +  \mathbf{\Sigma}_m^{1/2}\mathbf{E}_m^k, \quad k=1,2,\dots,n, 
\end{equation}
where $\mathbf{\Sigma}_m$ is an $m\times m$ unknown covariance matrix that is positive definite and the matrices $\mathbf{E}_m^k$ for $k=1,2,\dots, n$, are independent copies of an $m \times p$ random matrix with i.i.d. entries. This formulation allows correlation among the perturbations within each column of observed matrices. We focus particularly on the high-dimensional regime, where the number of constraints $m$ is large while keeping the number of observations $n$ small and finite.

\subsection{Assumptions and notation}
In this section, we introduce a set of technical assumptions for our linear quasi-shrinkage method with decision variables.

\begin{enumerate}[label=(\textbf{\theassumption}), ref=\theassumption]
    \assumption{ass:high dimensional regime} High-dimensional asymptotic regime: the number of constraints $m \rightarrow \infty$, with the number of variables $p$ allowed to increase together with $m$.
    \assumption{ass:bounded eigenvalue of covariance matrix} $0 < \inf\limits_{m}\lambda_{\min}\left(\mathbf{\Sigma}_m\right) \leq \sup\limits_{m}\lambda_{\max}\left(\mathbf{\Sigma}_m\right)< \infty$.
    \assumption{ass:entries of E} The entries of  $\mathbf{E}_m^k$ ($k=1,2,\dots, n$) have zero mean, unit variance and uniformly bounded absolute moments of order $4+\varepsilon$ in $m$, for some $\varepsilon >0$.
    \assumption{ass:independence of x from E} The decision vector $\bx$ is independent of the collection of noise matrices $\mathbf{E}_m^k$ ($k=1,2,\dots, n$).
 \end{enumerate} 
 
The high-dimensional regime described in Assumption \eqref{ass:high dimensional regime} is general enough to cover the classical random matrix regime adopted in \cite{huang2026linear}.  The covariance bounds in Assumption \eqref{ass:bounded eigenvalue of covariance matrix}, the moment condition in Assumption \eqref{ass:entries of E} and the independence condition in Assumption \eqref{ass:independence of x from E} are used to establish the asymptotic properties in Theorems \ref{th:vy convergence} and \ref{thm:alpha equivalence}.

Note that the sample average of $\tilde{\mathbf{A}}_m^k$ ($k=1,2,\dots,n$)  is given by
    \begin{equation}\label{eq:A_bar def}
\bar{\mathbf{A}}_m =\frac1n\sum\limits_{k=1}^n \tilde{\mathbf{A}}^k_m = \mathbf{A}_m + \frac{1}{\sqrt{n}}\mathbf{\Sigma}_m^{1/2} \left(\frac1{\sqrt{n}}\sum\limits_{k=1}^n \mathbf{E}_m^k\right) = \mathbf{A}_m +  \frac{1}{\sqrt{n}}\mathbf{\Sigma}_m^{1/2} \mathbf{E}_m,
\end{equation}
where $\mathbf{E}_m\coloneqq \frac1{\sqrt{n}}\sum\limits_{k=1}^n \mathbf{E}_m^k$ and $\mathbf{E}_m$ is again an $m \times p$ matrix with i.i.d. entries of zero mean, unit variance and finite $4 + \varepsilon$  moments.


For simplicity, we adopt the following notation throughout the paper.
\begin{definition}[Asymptotic equivalent]\label{def:Asymptotic equivalent}
    Suppose we have a sequence of random variables $\tilde{X}_{m}$. If
    \begin{equation}
        \left|\tilde{X}_{m} - X_{m}\right| \xrightarrow{a.s.} 0,
    \end{equation}
as $m \rightarrow \infty$, then the  sequence $X_{m}$ is called the asymptotic equivalent of $\tilde{X}_{m}$. We introduce the following notation for this relation:
\begin{equation*}
 \tilde{X}_{m} \overset{a.e.}{\sim} X_{m}.   
\end{equation*}
 \end{definition}

\begin{remark}\label{re:lp norm} 
   For a $p$-dimensional vector $\mathbf z=(z_1,\ldots,z_p)^\top$, we denote
\begin{equation}
\|\mathbf z\|
\coloneqq \left(\sum_{i=1}^p |z_i|^2\right)^{1/2}, 
\qquad
\|\mathbf z\|_q
\coloneqq \left(\sum_{i=1}^p |z_i|^q\right)^{1/q}, \quad q\ge 1.
\end{equation}
Here, $z_i$ denotes the $i$th component of $\mathbf z$. Additionally, for $q_1 \ge q_2 \ge 1$, the $\ell_q$ norms satisfy the following inequality,
\begin{equation*}
    \|\mathbf z\|_{q_1} \le \|\mathbf z\|_{q_2}.
\end{equation*}

\end{remark}

\subsection{Finite-dimension oracles}
Let $\mathbf A_m^*$ be an estimator for the true matrix $\bA$. For any decision vector \(\mathbf{x}\) satisfying the estimated constraints \({\mathbf A}_m^*\mathbf{x}\leq\mathbf b\), the violation of the true constraints satisfies
\begin{equation}\label{eq:cons vio bound}
\left\|(\mathbf A_m\mathbf{x}-\mathbf b)_+\right\| 
\leq
\left\|(\mathbf A_m - \mathbf A^*_m)\mathbf{x}\right\|,
\end{equation}
given that $$\mathbf A_m\mathbf{x}-\mathbf b =  \left( \mathbf A_m - \mathbf{A}_m^* \right)\mathbf{x} + \mathbf{A}_m^*\mathbf{x} -\mathbf b \leq \left(\mathbf A_m - \mathbf{A}_m^* \right)\mathbf{x}.$$ Here, \((\cdot)_+\) denotes the component-wise positive part. Thus, for a decision satisfying the estimated constraints, $\left\|( \mathbf A^*_m- \mathbf A_m)\mathbf{x}\right\|$ provides an upper bound on the magnitude of constraint violation of the true constraints. This motivates using the squared estimation error $\left\|(\mathbf A^*_m-\mathbf A_m)\mathbf{x}\right\|^2$ as our loss function.

\begin{theorem}
  For a given decision vector $\mathbf{x} \in \mathbf{X}$, consider the optimization problem
   \begin{subequations}\label{eq:loss opt problem}
       \begin{align}
        \min\limits_{\alpha_m, \beta_m} &\left\|\left(\mathbf{A}^*_m (\alpha_m, \beta_m) - \bA\right)\bx\right\|^2\\
         \mathrm{s.t.}\quad  &\mathbf{A}_m^*(\alpha_m, \beta_m) = \alpha_m \bar{\mathbf{A}}_m  +\beta_m \mathbf{U}_m,
       \end{align}
   \end{subequations}
where $\alpha_m$ and $\beta_m$ are called shrinkage coefficients and $\bU$ is a known,  fixed target matrix representing prior information about the true parameter matrix $\mathbf{A}_m$, as in \cite{huang2026linear}. Optimization problem \eqref{eq:loss opt problem} has a unique optimal solution if $\bbA\bx$ and $\bU\bx$ are linearly independent, given by  
\begin{subequations}\label{eq:finite oracles with x}
    \begin{align}
    \alpha_m^* &=\frac{(\bx^\top\bbA^\top\bA\bx)(\bx^\top\bU^\top\bU\bx)-(\bx^\top\bbA^\top\bU\bx)(\bx^\top\bA^\top\bU\bx)}{(\bx^\top\bbA^\top\bbA\bx)(\bx^\top\bU^\top\bU\bx)-(\bx^\top\bbA^\top\bU\bx)^2}, \label{finite oracles with x-alpha}\\
    \beta_m^* & = \frac{\bx^\top\bA^\top\bU\bx-\alpha_m^*(\bx^\top\bbA^\top\bU\bx)}{\bx^\top\bU^\top\bU\bx}\label{finite oracles with x-beta},
    \end{align}
\end{subequations}
which are called `finite-dimension oracles'.
\end{theorem}
\begin{proof}
Denote $L (\alpha_m, \beta_m) = \left\|\left(\mathbf{A}_m^*(\alpha_m, \beta_m) - \bA\right)\bx\right\|^2$. By completing the square first in $\beta_m$ and then in $\alpha_m$, we obtain 
{\small
\begin{equation}\label{eq:L finite oracle}
\begin{alignedat}{1}
   & L(\alpha_m, \beta_m)=\bx^\top\bU^\top\bU\bx\left(\beta_m-\frac{\bx^\top\bA^\top\bU\bx-\alpha_m(\bx^\top\bbA^\top\bU\bx)}{\bx^\top\bU^\top\bU\bx} \right)^2 \\
    & + \frac{(\bx^\top\bbA^\top\bbA\bx)(\bx^\top\bU^\top\bU\bx)-(\bx^\top\bbA^\top\bU\bx)^2}{\bx^\top\bU^\top\bU\bx}
    \left(\alpha_m-\frac{(\bx^\top\bbA^\top\bA\bx)(\bx^\top\bU^\top\bU\bx)-(\bx^\top\bbA^\top\bU\bx)(\bx^\top\bA^\top\bU\bx)}{(\bx^\top\bbA^\top\bbA\bx)(\bx^\top\bU^\top\bU\bx)-(\bx^\top\bbA^\top\bU\bx)^2} \right)^2\\
    &- \left(\left(\frac{(\bx^\top\bbA^\top\bA\bx)(\bx^\top\bU^\top\bU\bx)-(\bx^\top\bbA^\top\bU\bx)(\bx^\top\bA^\top\bU\bx)}{(\bx^\top\bbA^\top\bbA\bx)(\bx^\top\bU^\top\bU\bx)-(\bx^\top\bbA^\top\bU\bx)^2}\right)^2
    \frac{(\bx^\top\bbA^\top\bbA\bx)(\bx^\top\bU^\top\bU\bx)-(\bx^\top\bbA^\top\bU\bx)^2}{\bx^\top\bU^\top\bU\bx} \right.\\
    + & \left.\frac{(\bx^\top\bA^\top\bU\bx)^2}{\bx^\top\bU^\top\bU\bx}  -\bx^\top \bA^\top\bA\bx\right)\!.
\end{alignedat}
\end{equation}
}%
Note that $\bx^\top\bU^\top\bU\bx > 0$ and $(\bx^\top\bbA^\top\bbA\bx)(\bx^\top\bU^\top\bU\bx)-(\bx^\top\bbA^\top\bU\bx)^2 > 0$ by the strict Cauchy-Schwarz inequality under the assumption that $\bbA\bx$ and $\bU\bx$ are linearly independent. Hence, the loss function $L(\alpha_m, \beta_m)$ is uniquely minimized at the values $\alpha_m^*$ and $\beta_m^*$, given in  \eqref{eq:finite oracles with x}.
\end{proof}

The shrinkage coefficients $\alpha_m^*$ and $\beta_m^*$ and their
estimators depend on $\mathbf{x}$. For notational
simplicity, we suppress this dependence throughout the remainder
of the paper.

\begin{remark}\label{rem:finite dimension oracles for linear dependence}
The linear independence of $\bbA\bx$ and $\bU\bx$ implies that $\bbA\bx \neq \mathbf{0}$ and $\bU\bx \neq  \mathbf{0}$, which in turn implies that $\bx \neq \mathbf{0}$. In the case that $\bbA\bx$ and $\bU\bx$ are linearly dependent, we discuss the following scenarios:
\begin{enumerate}
    \item If $\bbA\bx$ and $\bU\bx$ are linearly dependent with $\bbA\bx \neq \mathbf{0}$, we have $\mathbf{A}_m^*(\alpha_m, 0) = \alpha_m \bbA$ and 
    \begin{equation}
    \begin{aligned}
    L(\alpha_m, 0)  &= \left\|\left(\mathbf{A}^*_m - \bA\right)\bx\right\|^2 \\
    &= \bx^\top\bbA^\top\bbA\bx \left(\alpha_m - \frac{\bx^\top\bbA^\top\bA\bx}{\bx^\top\bbA^\top\bbA\bx}\right)^2 + \bx^\top\bA^\top\bA\bx- \frac{\left(\bx^\top\bbA^\top\bA\bx\right)^2}{\bx^\top\bbA^\top\bbA\bx}.
    \end{aligned}
\end{equation}
Thus,  $L(\alpha_m, 0)$ is minimized at $\alpha_m^* = \frac{\bx^\top\bbA^\top\bA\bx}{\bx^\top\bbA^\top\bbA\bx}$. 
\item If $\bbA\bx$ and $\bU\bx$ are linearly dependent with $\bbA\bx = \mathbf{0}$ and $\bU\bx \neq \mathbf{0}$, we have that $\mathbf{A}_m^*(0, \beta_m) = \beta_m \bU$ and 
\begin{equation}
\begin{aligned}
    L(0, \beta_m)  &= \left\|\left(\mathbf{A}^*_m - \bA\right)\bx\right\|^2 \\
    &= \bx^\top\bU^\top\bU\bx \left(\beta_m - \frac{\bx^\top\bU^\top\bA\bx}{\bx^\top\bU^\top\bU\bx}\right)^2 + \bx^\top\bA^\top\bA\bx - \frac{\left(\bx^\top\bU^\top\bA\bx\right)^2}{\bx^\top\bU^\top\bU\bx}.
    \end{aligned}
\end{equation}
Thus,  $L(0, \beta_m)$ is minimized at $\beta_m^* = \frac{\bx^\top\bU^\top\bA\bx}{\bx^\top\bU^\top\bU\bx}$. 
\item If $\bbA\bx = \bU\bx = \mathbf{0}$, we set $\mathbf{A}_m^*(1,0) = \bbA$, i.e., 
    \begin{equation}
        \alpha_m^* = 1, \quad \beta_m^* =0.
    \end{equation}
\end{enumerate}

 For the remainder of this subsection and Subsection \ref{sec:bonafide estimators}, we focus on the finite-dimension oracles $\alpha_m^*$ and $\beta_m^*$ under the assumption that $\bbA\bx$ and $\bU\bx$ are linearly independent. The case of linear dependence is addressed in Remark \ref{rem:bonafide for linear dependence}.   
\end{remark}

Rewriting formula \eqref{finite oracles with x-alpha} by dividing both the numerator and the denominator by $\left(\bx^\top\bU^\top\bU\bx\right) \|\bx\|^2$, i.e., $\|\bU\bx\|^2\|\bx\|^2$, and defining 
\begin{equation}\label{eq:y_ybar_v_def}
    \by \coloneqq \frac{\bA \bx}{\|\bx\|}, \quad \bby \coloneqq \frac{\bbA \bx}{\|\bx\|},\quad  \bv \coloneqq \frac{\bU\bx}{\|\bU \bx\|},
\end{equation}
 we obtain
\begin{equation}\label{eq:finite oracles of alpha with yP}
    \begin{aligned}
         \alpha_m^*
        & = \frac{\frac{\bx^\top\bbA^\top\bA\bx}{\|\bx\|^2} - \left(\frac{\bx^\top\bbA^\top}{\|\bx\|}\frac{\bU\bx}{\|\bU\bx\|}\right)\left(\frac{\bx^\top\bA^\top}{\|\bx\|}\frac{\bU\bx}{\|\bU\bx\|}\right)}{\frac{\bx^\top\bbA^\top\bbA\bx}{\|\bx\|^2} - \left(\frac{\bx^\top\bbA^\top}{\|\bx\|}\frac{\bU\bx}{\|\bU\bx\|}\right)^2}\\
        &= \frac{\bby^\top \by - (\bv^\top\bby)(\bv^\top\by)}{\bby^\top \bby - (\bv^\top\bby)^2} 
        = \frac{\bby^\top(\bI -\bv\bv^\top)\by}{\bby^\top(\bI - \bv\bv^\top)\bby} = \frac{\bby^\top\bP\by}{\bby^\top\bP\bby},
    \end{aligned}
\end{equation}
where 
\begin{equation}\label{eq:P}
\bP \coloneqq  \bI -\bv\bv^\top.
\end{equation}
 Since  $\|\bv\| = 1$, $\mathbf{P}_m$ is an orthogonal projection matrix. Hence, $\lambda_{\max}\left(\bP\right) = 1$ and $\mathrm{tr}\left(\bP\right) = m-1$. Using the same notation to rewrite \eqref{finite oracles with x-beta}, we obtain
\begin{equation}\label{eq:hatA x oracle}
\begin{aligned}
    \mathbf{A}_m^* \left(\alpha_m^*, \beta_m^*\right) \bx & =  \left(\alpha_m^*\bby + (\bv^\top\by - \alpha_m^*\bv^\top \bby)\bv\right)\|\bx\|\\
    & = \left(\alpha_m^* \bP \bby + (\bv^\top\by) \bv\right)\|\bx\|\\
    & = \left(\frac{\bby^\top\bP\by}{\bby^\top\bP\bby} \bP \bby + \left(\frac1{\sqrt{m}}\bv^\top\by\right) \left(\sqrt{m}\bv\right)\right)\|\bx\|,
    \end{aligned}
\end{equation}
 where the scaling $\frac1{\sqrt{m}}$ is introduced in the coefficient of $\bv$ for the subsequent analysis. Conditional on the decision vector $\bx$, the vector $\bby = \frac{\bbA \bx}{\|\bx\|}$ is observed from the sample, whereas $\by = \frac{\bA \bx}{\|\bx\|}$ depends on the unknown matrix $\bA$. Consequently, we focus on estimating the two oracle coefficients
\begin{equation}\label{eq:finite oracles of alpha and gamma with x}
  \alpha_m^* =\frac{\bby^\top\bP\by}{\bby^\top\bP\bby}  = 1- \frac{\left(\bby^\top\bP\bby - \bby^\top\bP\by\right)}{\bby^\top\bP\bby} \quad \text{and}\quad \gamma_m^*: = \frac1{\sqrt{m}}\bv^\top\by.
  \end{equation}
Therefore, we consider the following representation for the subsequent statistical analysis: 
\begin{equation*}
     \mathbf{A}_m^* \left(\alpha_m^*, \beta_m^*\right) \bx =  \left(\alpha_m^*\bP \bby +\gamma_m^* \left(\sqrt{m}\bv\right)\right)\|\bx\|.
\end{equation*}

\begin{remark}
Using \eqref{eq:L finite oracle},  \eqref{eq:y_ybar_v_def} and \eqref{eq:finite oracles of alpha with yP}, the minimal loss is given by
\begin{equation}\label{eq:loss of L finite}
\begin{aligned}
L^*_m &\coloneqq L(\alpha_m^*, \beta_m^*) \\  
       &= \left(- (\alpha_m^*)^2 \left(\bby^\top\bby - \left(\bv^\top\bby\right)^2\right) -  \left(\bv^\top\by\right)^2 + \mathbf{y}_m^\top\mathbf{y}_m\right)\|\bx\|^2\\
       & = \left(- (\alpha_m^*)^2 \left(\bby^\top\mathbf{I}_m\bby - \bby^\top\left(\bv\bv^\top\right)\bby\right) -  \by^\top\left(\bv\bv^\top\right)\by + \mathbf{y}_m^\top\bI\mathbf{y}_m\right) \|\bx\|^2\\
       & = \left(-(\alpha_m^*)^2\left(\bby^\top\bP\bby\right) +\by^\top\bP\by\right)\|\bx\|^2 \\
       & = \left(-\left(\frac{\bby^\top\bP\by}{\bby^\top\bP\bby}\right)^2\left(\bby^\top\bP\bby\right)+\by^\top\bP\by\right)\|\bx\|^2 \\
       & = \left(-\alpha_m^*\left(\bby^\top\bP\by\right) +\by^\top\bP\by\right)\|\bx\|^2.
\end{aligned}
\end{equation}
\end{remark}

\subsection{Bona fide estimators}\label{sec:bonafide estimators}
Since the finite-dimension oracles $\alpha_m^*$ and $\gamma_m^*$ in \eqref{eq:finite oracles of alpha and gamma with x} are not applicable in practice because they contain the unknown matrix $\bA$, we study the asymptotic behaviors of $\alpha_m^*$ and $\gamma_m^*$ and find their applicable equivalents. Throughout this section, $\mathbb{E}$ and $\mathbb{P}$ denote expectation and probability conditional on the decision vector $\mathbf{x}$, unless stated otherwise. Since $\mathbf{x}$ is independent of $\mathbf{E}_m$, this conditioning preserves the distributional assumptions on $\mathbf{E}_m$.

Combining \eqref{eq:A_bar def} and \eqref{eq:y_ybar_v_def}, we have
\begin{equation*}
    \bby = \frac{\bbA \bx}{\|\bx\|} = 
    \frac{\bA \bx}{\|\bx\|} + \frac1{\sqrt{n}}\bS^{1/2}\frac{\bE\bx}{\|\bx\|} = \by + \frac{1}{\sqrt{n}} \bS^{1/2} \bd\xi_m, 
\end{equation*}
where $\bE: = \frac1{\sqrt{n}}\sum\limits_{k=1}^n \bE^k$ and $\bd\xi_m: = \frac{\bE\bx}{\|\bx\|}$. Note that
\begin{equation}\label{eq:xi def}
\xi_{m,i}
=
\sum_{j=1}^{p}
\mathbf{E}_{m,ij}\frac{x_{j}}{\|\mathbf{x}\|},
\end{equation}
where $\xi_{m,i}$ denotes the $i$-th entry of $\boldsymbol\xi_m$, $x_j$ denotes the $j$-th entry of $\bx$ and $\mathbf{E}_{m,ij}$ is the $(i,j)$-th entry of the matrix $\mathbf{E}_m$. 
By Rosenthal's inequality (see, e.g., \cite{rosenthal1970subspaces}),
\begin{align}
\mathbb{E}\left|\xi_{m,i}\right|^{4+\varepsilon}
&\leq
C
\left(
\left(
\sum_{j=1}^{p}
\frac{x_j^2}{\|\mathbf{x}\|^2}
\right)^{\frac{4+\varepsilon}{2}}
+
\sum_{j=1}^{p}
\frac{|x_j|^{4+\varepsilon}}
{\|\mathbf{x}\|^{4+\varepsilon}}
\mathbb{E}|\mathbf{E}_{m,ij}|^{4+\varepsilon}
\right),
\nonumber 
\end{align}
where 
\[
\sum_{j=1}^{p}
\frac{x_{j}^2}{\|\mathbf{x}\|^2}=1,
\qquad
\sum_{j=1}^{p}
\frac{|x_{j}|^{4+\varepsilon}}
{\|\mathbf{x}\|^{4+\varepsilon}}
\leq 1,
\]
and the $4+\varepsilon$ moments of the entries of
$\mathbf{E}_m$  are uniformly bounded in $m$. Hence, conditional on $\bx$, the entries of $\boldsymbol\xi_m$ are i.i.d. with mean zero and variance one, and uniformly bounded   $4+\varepsilon$ moments.

To obtain the data-driven estimators for $\alpha_m^*$ and $\gamma_m^*$ shown in \eqref{eq:finite oracles of alpha and gamma with x}, we introduce the following lemmas first. The following is a direct consequence of the Borel-Cantelli lemma (see, e.g., \cite{shiryaev2016probability}).
\begin{lemma}\label{lemma:Borel Cantelli}
Let $X_m$ ($m=1,2,\dots$) be a sequence of random variables. If 
\begin{equation}
    \sum\limits_{m=1}^\infty\mathbb{P}\left(\left|X_m - \mathbb{E}\left(X_m\right)\right| > \frac1{m^\delta}\right) <\infty,
\end{equation}
    for some $\delta >0$, then $X_m - \mathbb{E}\left(X_m\right) \xrightarrow{a.s.} 0$.
\end{lemma}

\begin{lemma}\label{le:trace PS to power k}
Recalling \eqref{eq:P}, for any $k\geq 1$, we have
\begin{equation}\label{eq:trace PS to power k}  \mathrm{tr}\left(\left(\bP\bS\right)^k\right) = O\left(\mathrm{tr}\left(\bS\right)\right)\!. 
\end{equation}
\end{lemma}
\begin{proof}
    See Appendix \ref{app:proofs}.
\end{proof}

\begin{lemma}\label{lemma:trace PSigma order}
Under Assumption \eqref{ass:bounded eigenvalue of covariance matrix} that $0 < \inf\limits_{m}\lambda_{\min}\left(\mathbf{\Sigma}_m\right) \leq \sup\limits_{m}\lambda_{\max}\left(\mathbf{\Sigma}_m\right)< \infty$, we have that
\begin{equation}\label{eq:tracePS=Theta(m)}
    \mathrm{tr}\left(\bP\bS\right)=\Theta(m).
\end{equation}
\end{lemma}
\begin{proof}
    See Appendix \ref{app:proofs}.
\end{proof}

 First, we consider the asymptotic behavior of the quantity $\gamma_m^*  =\frac1{\sqrt{m}}\bv^\top\by$.
\begin{theorem}\label{th:vy convergence}
    Under Assumptions \eqref{ass:high dimensional regime} to \eqref{ass:independence of x from E}, 
    \begin{equation}\label{eq:yv convergence}
         \widehat{\gamma}_m^*: =\frac1{\sqrt{m}} \left(\bv^\top\bby\right)  \overset{a.e.}{\sim}   \gamma_m^* = \frac1{\sqrt{m}} \left(\bv^\top\by\right),
    \end{equation}
i.e.,  $\widehat{\gamma}_m^*$ is a consistent estimator for $\gamma_m^*$, where $\bv$, $\by$ and $\bby$ are defined in \eqref{eq:y_ybar_v_def}. Additionally, it holds that
\begin{equation}
    \left|\frac1{\sqrt{m}}\bv^\top\bby-\frac1{\sqrt{m}}\bv^\top\by\right| = O_{a.s.}\left(m^{-\delta}\right)
\end{equation}
for $0 < \delta < \frac12-\frac1{4 +\varepsilon}$.
\end{theorem}

\begin{proof}
   Note that $\mathbb{E}\left(\frac1{\sqrt{m}}\bv^\top\bby\right) = \frac1{\sqrt{m}}\bv^\top\by$. For any $\delta>0$, we have
   \begin{equation}\label{markov yv}    \mathbb{P}\left(\left|\frac1{\sqrt{m}}\left(\bv^\top\bby-\bv^\top\by\right)\right| >\frac1{m^\delta} \right) \leq\frac1{m^{2+\frac{\varepsilon}2 - \delta(4+\varepsilon)}}\mathbb{E}\left(|\bv^\top\bby - \bv^\top\by|^{4+\varepsilon}\right)
   \end{equation}
by Markov's inequality.

Denote $\nu_{4+\varepsilon}$ as the finite $4+\varepsilon$ moment of the entries of $\bd\xi_m$. Applying Rosenthal's inequality (see, e.g., \cite{rosenthal1970subspaces}), we have
\begin{equation}\label{eq:vy rosenthal inequality}
 \begin{aligned}
     \frac1{m^{2+\frac{\varepsilon}2 - \delta(4+\varepsilon)}}\mathbb{E}\left(|\bv^\top\bby - \bv^\top\by|^{4+\varepsilon}\right) &= \frac1{m^{2+\frac{\varepsilon}2 - \delta(4+\varepsilon)}n^{2+\frac{\varepsilon}2}}\mathbb{E}\left(\left|\bv^\top\bS^{1/2}\bd\xi_m\right|^{4+\varepsilon} \right) \\
     &\leq \frac{ C}{m^{2+\frac{\varepsilon}2 - \delta(4+\varepsilon)}n^{2+\frac{\varepsilon}2}}\left(\left\|\bS^{1/2}\bv\right\|^{4+\varepsilon} + \nu_{4+\varepsilon}\|\bS^{1/2}\bv\|_{4+\varepsilon}^{\,4+\varepsilon}  \right)
 \end{aligned}
 \end{equation}
 where $C$ is a constant dependent on $4+\varepsilon$. Note that $\|\bS^{1/2}\bv\|_{4+\varepsilon}^{\,4+\varepsilon} \leq \|\bS^{1/2}\bv\|^{4+\varepsilon}$ according to Remark \ref{re:lp norm} and $\|\bS^{1/2}\bv\|^2 \leq \lambda_{\max}\left(\bS\right)\|\bv\|^2 = \lambda_{\max}\left(\bS\right)$. Thus, 
 \begin{equation*}
     \begin{aligned}
     \frac1{m^{2+\frac{\varepsilon}2 - \delta(4+\varepsilon)}}\mathbb{E}\left(|\bv^\top\bby - \bv^\top\by|^{4+\varepsilon}\right) &\leq \frac{C}{m^{2+\frac{\varepsilon}2 - \delta(4+\varepsilon)}n^{2+\frac{\varepsilon}2}} \left(\left\|\bS^{1/2}\bv\right\|^{4+\varepsilon} + \nu_{4+\varepsilon}\|\bS^{1/2}\bv\|^{4+\varepsilon}  \right)\\
     & \leq \frac{C}{m^{2+\frac{\varepsilon}2 - \delta(4+\varepsilon)}n^{2+\frac{\varepsilon}2}} O\left(\left(\lambda_{\max}\left(\bS\right)\right)^{2+\frac{\varepsilon}2}\right)\!.
     \end{aligned}
 \end{equation*}
Consequently, we have
\begin{equation*}
\mathbb{P}\left(\left|\frac1{\sqrt{m}}\left(\bv^\top\bby-\bv^\top\by\right)\right| >\frac1{m^\delta} \right)= O\left(\frac1{ m^{2+\frac{\varepsilon}2 - \delta(4+\varepsilon)}}\right) =  O\left(\frac1{ m^{1 +\left(1+\frac{\varepsilon}2 - \delta(4+\varepsilon)\right)}}\right)\!. 
\end{equation*}
Thus,   
\begin{equation*} \sum\limits_{m=1}^\infty\mathbb{P}\left(\left|\frac1{\sqrt{m}}\left(\bv^\top\bby-\bv^\top\by\right)\right| >\frac1{m^\delta} \right) <\infty
\end{equation*}
for $1+\frac{\varepsilon}2 - \delta(4+\varepsilon) > 0$, i.e., $\delta < \frac{1+\frac\varepsilon2}{4+\varepsilon} = \frac12-\frac1{4 +\varepsilon}$. Therefore, $$\frac1{\sqrt{m}}\bv^\top\bby \overset{a.e.}{\sim} \frac1{\sqrt{m}} \bv^\top\by$$ as $m \rightarrow \infty$ according to Lemma \ref{lemma:Borel Cantelli}. Moreover, the same Borel–Cantelli argument yields
\begin{equation*}
    \left|\frac1{\sqrt{m}}\bv^\top\bby-\frac1{\sqrt{m}}\bv^\top\by\right| = O_{a.s.}\left(m^{-\delta}\right)
\end{equation*}
for $0 < \delta < \frac12-\frac1{4 +\varepsilon}$.
\end{proof}

\begin{remark}\label{re:convergence rate 1}
Theorem \ref{th:vy convergence} implies almost sure convergence at any polynomial rate $m^{-\delta}$ with $0 < \delta < \frac12-\frac1{4 +\varepsilon}$. If moments of arbitrarily high order are available, the admissible exponent can be chosen arbitrarily close to $\frac12$. As the available moment order approaches four from above, the upper bound of the admissible exponent approaches $\frac14$.
\end{remark}

Next, we study the asymptotic equivalent of  $\alpha_m^*$. Recalling from \eqref{eq:finite oracles of alpha with yP} that the denominator of $\alpha_m^*$ is $\bby^\top\bP\bby$ where $\bby = \frac{\bbA\bx}{\|\bx\|}$ depends on $\bbA$ (which is known from the sample) and $\bP$ (defined in \eqref{eq:P}) depends on the prespecified matrix $\bU$, it suffices to construct a good estimator for the numerator in $\alpha_m^*$, i.e., $\bby^\top\bP\bby - \bby^\top\bP\by$.

Define $\Delta_{m}: =  \bby^\top\bP\bby - \bby^\top\bP\by$. Then,
\begin{equation}\label{eq:Delta}
\begin{aligned}
\Delta_m  &= \bby^\top\bP\bby - \bby^\top\bP\by
=  \bby^\top\bP\left(\by+ \frac{1}{\sqrt{n}} \bS^{1/2}\bd\xi_m\right) -  \bby^\top\bP\by \\
& =  \frac{1}{\sqrt{n}} \bby^\top\bP \left(\bS^{1/2}\bd\xi_m\right) =  \frac{1}{n}\left(\bS^{1/2}\bd\xi_m\right)^\top \bP\left(\bS^{1/2}\bd\xi_m\right) +  \frac{1}{\sqrt{n}}  \by^\top \bP \left(\bS^{1/2}\bd\xi_m\right) \\
&= \Delta_{1,m} + \Delta_{2,m},
\end{aligned}
\end{equation}
where $\Delta_{1,m}: = \frac{1}{n} \bd\xi_m^\top \left(\left(\bS^{1/2}\right)^\top \bP\bS^{1/2}\right) \bd\xi_m$ and $\Delta_{2,m}: = \frac{1}{\sqrt{n}}  \by^\top \bP \left(\bS^{1/2}\bd\xi_m\right)$.

\begin{lemma}\label{lemma:Delta1 convergence}
Under Assumptions \eqref{ass:high dimensional regime} to \eqref{ass:independence of x from E},
   \begin{equation}\label{eq:Delta1 convergence}
        \begin{aligned}
        \frac{1}m \Delta_{1,m} \overset{a.e.}{\sim}\frac1{nm} \mathrm{tr}\left(\bP\bS\right).
     \end{aligned}   
    \end{equation}
Additionally, 
\begin{equation*}
\left|\frac1m\Delta_{1,m} - \frac1m\mathbb{E}\left(\Delta_{1,m}\right)\right| = O_{a.s.} \left(m^{-\delta}\right)
\end{equation*}
for $0< \delta <\frac12 - \frac{2}{4+\varepsilon}$.
\end{lemma}

\begin{proof}
   According to the Markov inequality, for any $\delta> 0$, we have
\begin{equation*}
   \mathbb{P}\left(\left|\frac{\Delta_{1,m} - \mathbb{E}\left(\Delta_{1,m}\right)}m\right| >\frac1{m^\delta} \right) \leq \frac1{m^{2+\frac{\varepsilon}2 - \delta(2+\frac\varepsilon2)}}\mathbb{E}\left(\left|\Delta_{1,m} - \mathbb{E}\left(\Delta_{1,m}\right)\right|^{2+\frac{\varepsilon}2}\right),
\end{equation*}
where
\begin{equation}\label{eq:Delta1 inequality}
\begin{aligned}
   &\frac1{m^{2+\frac{\varepsilon}2 - \delta(2+\frac\varepsilon2)}}\mathbb{E}\left( \left|\Delta_{1,m} - \mathbb{E}\left(\Delta_{1,m}\right) \right|^{2+\frac{\varepsilon}2}\right) \\
   \leq &\, \frac{C}{m^{2+\frac{\varepsilon}2 - \delta(2+\frac\varepsilon2)}n^{2+\frac{\varepsilon}2}}\left( \left(\nu_4 \mathrm{tr}\left(\left(\bP\bS\right)^2\right)\right)^{1+\frac{\varepsilon}4} + \nu_{4+\varepsilon}\mathrm{tr}\left(\left(\bP \bS\right)^{2+\frac{\varepsilon}2}\right) \right)
   \end{aligned}
\end{equation}
according to Lemma B.26 in \cite{bai2010spectral}, $C$ is a constant dependent on $4+\varepsilon$ only and $\nu_k: =\sup_{m\ge 1}\sup\limits_{1\leq i \leq m} \mathbb{E}\left(\left|\xi_{m,i}\right|^k\right) <\infty$ by the moment bound derived after \eqref{eq:xi def}. Note that
\begin{equation*}
\begin{aligned} \left(\mathrm{tr}\left(\left(\bP\bS\right)^2\right)\right)^{1+\frac{\varepsilon}4} = O\left(\left(\mathrm{tr}\left(\bS\right)\right)^{1+\frac{\varepsilon}4}\right), \quad\mathrm{tr}\left(\left(\bP \bS\right)^{2+\frac{\varepsilon}2}\right) = O\left(\mathrm{tr}\left(\bS\right)\right)
\end{aligned}
\end{equation*}
by Lemma \ref{le:trace PS to power k}. Thus, we have
\begin{equation*}
    \frac1{m^{2+\frac{\varepsilon}2 - \delta(2+\frac\varepsilon2)}}\mathbb{E}\left( \left|\Delta_{1,m} - \mathbb{E}\left(\Delta_{1,m}\right) \right|^{2+\frac\varepsilon2}\right) =  \frac1{m^{1+\frac{\varepsilon}4 - \delta(2+\frac\varepsilon2)}n^{2+\frac{\varepsilon}2}}O\left(\left(\mathrm{tr}\left(\frac{\bS}{m}\right)\right)^{1+\frac{\varepsilon}4} \right),
\end{equation*}
where $\sup\limits_{m} \left(\mathrm{tr}\left(\frac{\bS}{m}\right)\right)^{1+\frac{\varepsilon}4} <\infty$, which is implied by Assumption \eqref{ass:bounded eigenvalue of covariance matrix}. Consequently,
\begin{equation*}
\mathbb{P}\left(\left|\frac{\Delta_{1,m} - \mathbb{E}\left(\Delta_{1,m}\right)}m\right| >\frac1{m^\delta} \right) = O\left(\frac1{m^{1+\frac{\varepsilon}4-\delta(2+\frac\varepsilon2)}}\right)\!.
\end{equation*}
Thus,  
\begin{equation}
     \sum\limits_{m=1}^\infty\mathbb{P}\left(\left|\frac{\Delta_{1,m} - \mathbb{E}\left(\Delta_{1,m}\right)}m\right| >\frac1{m^\delta} \right)  < \infty
\end{equation}
for any $\frac{\varepsilon}4-\delta(2+\frac\varepsilon2)>0$, i.e., $\delta < \frac{\varepsilon}{8+2\varepsilon} = \frac12 - \frac{2}{4+\varepsilon}$. Therefore, by Lemma \ref{lemma:Borel Cantelli}, 
\begin{equation}\label{eq:Delta1 convergence pre}
\frac{1}{m}\Delta_{1,m} \overset{a.e.}{\sim} \frac1m\mathbb{E}\left(\Delta_{1,m}\right) = \frac1{mn} \mathrm{tr}\left(\bP\bS\right).
\end{equation} 
Moreover, the same Borel–Cantelli argument yields
\begin{equation}
    \left|\frac1m\Delta_{1,m} - \frac1m\mathbb{E}\left(\Delta_{1,m}\right)\right| = O_{a.s.} \left(m^{-\delta}\right)
\end{equation}
for $0 < \delta < \frac12 - \frac{2}{4+\varepsilon}$.
\end{proof}

\begin{remark}\label{re:convergence rate Delta_1}
Lemma \ref{lemma:Delta1 convergence} implies almost sure convergence at any polynomial rate $m^{-\delta}$ with $0 < \delta < \frac12-\frac2{4 +\varepsilon}$. If moments of arbitrarily high order are available, the admissible exponent can be chosen arbitrarily close to $\frac12$. As the available moment order approaches four from above, the upper bound of the admissible exponent tends to zero.
\end{remark}

\begin{lemma}\label{lemma:Delta2 convergence}
Define
\begin{equation}\label{eq:sm def}
    s_m : = \by^\top \bP 
    \by = \|\bP\by\|^2.
\end{equation}
Under Assumptions \eqref{ass:high dimensional regime} to \eqref{ass:independence of x from E}, 
\begin{equation}\label{eq:Delta2 convergence}
        \frac{\Delta_{2,m}}{r_m}= O_{a.s.}\left(r_m^{-\delta}\right)
    \end{equation}
for $0 < \delta < \frac12 - \frac1{4+\varepsilon}$, where $r_m:  =\max(m, s_m)$.


\end{lemma}

\begin{proof}
Note that we have $\mathbb{E}\left(\Delta_{2,m}\right) = 0$ and
\begin{equation}\label{eq:P(Delta_2)}
   \mathbb{P}\left(\left|\frac{\Delta_{2,m}}{r_m}\right| >\frac1{r_m^\delta} \right)
   \leq \frac{1}{r_m^{(1-\delta)(4+\varepsilon)} }\mathbb{E}\left(\left|\Delta_{2,m}  \right|^{4+\varepsilon}\right)\!.
\end{equation} 
Proceeding as in \eqref{eq:vy rosenthal inequality}, by Rosenthal's inequality (see, e.g., \cite{rosenthal1970subspaces}) and Remark \ref{re:lp norm},
\begin{equation*}
\begin{aligned}
    \frac{1}{r_m^{(1-\delta)(4+\varepsilon)} }\mathbb{E}\left(\left|\Delta_{2,m}  \right|^{4+\varepsilon}\right) &\leq  \frac{C}{r_m^{(1-\delta)(4+\varepsilon)} } \left(\|\bS^{1/2}\bP \by\|^{4+\varepsilon} + \nu_{4+\varepsilon} \|\bS^{1/2}\bP \by\|_{4+\varepsilon}^{\,4+\varepsilon} \right) \\
& \leq \frac{C}{r_m^{(1-\delta)(4+\varepsilon)} } \left(\|\bS^{1/2}\bP \by \|^{4+\varepsilon} + \nu_{4+\varepsilon} \|\bS^{1/2}\bP \by\|^{4+\varepsilon} \right)\!,
\end{aligned}
\end{equation*}
where $C$ is a constant dependent on $4+\varepsilon$ only and $\nu_k: =\sup\limits_{1\leq i \leq m} \mathbb{E}\left(\left|\xi_{m,i}\right|^k\right)$.
Due to Ruhe's trace inequality (see, e.g., \cite{ruhe1970}),
\begin{equation*}
      \left(\|\bS^{1/2}\bP \by \|^2\right)^{2+\frac{\varepsilon}{2}} \leq  \left(\lambda_{\max}\left(\bS\right)\|\bP\by\|^2 \right)^{2+\frac{\varepsilon}{2}} = O\left(s_m^{2+\frac{\varepsilon}2}\right),
\end{equation*}
where the last bound follows from the fact that $\lambda_{\max}\left(\bS\right)$ is uniformly bounded over $m$ according to Assumption \eqref{ass:bounded eigenvalue of covariance matrix}. Thus, we have that
\begin{equation}
    \frac{1}{r_m^{(1-\delta)(4+\varepsilon)} }\mathbb{E}\left(\left|\Delta_{2,m}  \right|^{4+\varepsilon}\right)  = O\left( \frac{1}{r_m^{(1-\delta)(4+\varepsilon)}} s_m^{2+\frac{\varepsilon}2}\right) = O\left( 
    \frac{1}{r_m^{2+\frac{\varepsilon}2 - \delta(4+\varepsilon)}}\right)
\end{equation}
where the last bound is due to the fact that $s_m \leq r_m$, and 

\begin{equation}
  \sum\limits_{m=1}^{\infty} \frac{1}{r_m^{2+\frac{\varepsilon}2 - \delta(4+\varepsilon)}}    <\infty
\end{equation}
for $2+\frac{\varepsilon}2 - \delta(4+\varepsilon)>1$, i.e., $\delta < \frac12  - \frac1{4+\varepsilon}$. Recalling \eqref{eq:P(Delta_2)} and applying Lemma \ref{lemma:Borel Cantelli}, we obtain
\begin{equation}
\frac{\Delta_{2,m}}{r_m}= O_{a.s.}\left(r_m^{-\delta}\right)
\end{equation}
for $0 < \delta < \frac12  - \frac1{4+\varepsilon}$. \qedhere

\end{proof}
\begin{remark}\label{re:convergence rate Delta_2}
Lemma \ref{lemma:Delta2 convergence} implies almost sure convergence at any polynomial rate ${r_m}^{-\delta}$, with $0 < \delta < \frac12-\frac1{4 +\varepsilon}$. If moments of arbitrarily high order of the entries of \,$\mathbf{E}_m^k$ are available, the admissible exponent can be chosen arbitrarily close to $\frac12$. As the available moment order approaches four from above, the upper bound on the admissible exponent approaches $\frac14$.
\end{remark}

\begin{theorem}\label{thm:alpha equivalence}
Under Assumptions \eqref{ass:high dimensional regime} - \eqref{ass:independence of x from E}, 
\begin{equation}\label{eq:alpha equivalence}
    \alpha_m^* \overset{a.e.}{\sim} 1 - \frac{\frac1{n}\mathrm{tr}\left(\bP\bS\right)}{\by^\top\bP\by + \frac1{n}\mathrm{tr}\left(\bP\bS\right)}: =\alpha^*  ,
\end{equation}
where $\alpha^* \overset{a.e.}{\sim} 1 - \frac{\frac1{n}\mathrm{tr}\left(\bP\bS\right)}{\bby^\top \bP \bby}$ and $\alpha^*$ is called the `asymptotic oracle'. Note that $\alpha^* \in [0,1)$.

\end{theorem}

\begin{proof}
 Recall from \eqref{eq:finite oracles of alpha and gamma with x} and \eqref{eq:Delta} that 
 \begin{equation}
     \alpha_m^*  = 1 - \frac{\Delta_m}{\bby^\top \bP \bby} =1 - \frac{\Delta_{1,m} + \Delta_{2,m}}{s_m + \Delta_{1,m} +2\Delta_{2,m}},
 \end{equation}
where $s_m$ is defined in \eqref{eq:sm def}. According to Lemma \ref{lemma:Delta1 convergence} and Lemma \ref{lemma:Delta2 convergence}, 
\begin{equation}
\begin{aligned}
     &\Delta_{1,m} =  \frac1{n}\mathrm{tr}\left(\bP \bS\right)  + o(m), \quad \Delta_{2,m} = o\left(r_m\right) 
\end{aligned}
 \end{equation}
almost surely under Assumptions \eqref{ass:high dimensional regime} - \eqref{ass:independence of x from E}. Consequently, 
\begin{equation}
  \bby^\top \bP \bby =   s_m + \Delta_{1,m} +2\Delta_{2,m} = s_m +  \frac1{n}\mathrm{tr}\left(\bP \bS\right)  + o(r_m).
\end{equation}
Hence,
\begin{equation}
\begin{aligned}
    \alpha_m^* =  1 - \frac{\Delta_m}{\bby^\top \bP \bby} 
    =1 - \frac{\Delta_{1,m} + \Delta_{2,m}}{s_m + \Delta_{1,m} +2\Delta_{2,m}} 
    = 1 - \frac{\frac1{n}\mathrm{tr}\left(\bP \bS\right)  + o(r_m)}{s_m +  \frac1{n}\mathrm{tr}\left(\bP \bS\right)  + o(r_m)}. 
\end{aligned}
\end{equation}
Note that $\frac1{n}\mathrm{tr}\left(\bP \bS\right) = \Theta(m)$ according to Lemma \ref{lemma:trace PSigma order} and $r_m = \max(s_m, m)$, so we have
\begin{equation}
    \alpha_m^*  =   1 - \frac{\frac1{n}\mathrm{tr}\left(\bP \bS\right)}{s_m +  \frac1{n}\mathrm{tr}\left(\bP \bS\right)} + o(1)=\alpha^* + o(1)
\end{equation}
almost surely as $m \rightarrow \infty$.
Similarly,
\begin{equation}
\begin{aligned}\label{eq:alpha_bonafide-alpha_oracle}
    \alpha_m^* -  \left(1 - \frac{\frac1{n}\mathrm{tr}\left(\bP\bS\right)}{\bby^\top \bP \bby}\right) &=  \frac{\frac1{n}\mathrm{tr}\left(\bP \bS\right) - \Delta_{1,m} - \Delta_{2,m}}{s_m + \Delta_{1,m} +2\Delta_{2,m} }\\
    & =  - \frac{ \left(\Delta_{1,m}  -\frac1{n}\mathrm{tr}\left(\bP \bS\right)\right) +o(r_m) }{s_m + \Delta_{1,m} +2\Delta_{2,m} }
   \\
    & = - \frac{o(m) + o(r_m)}{s_m + \Theta(m) + o(r_m)} =o(1)
\end{aligned}   
\end{equation}
almost surely as $m \rightarrow \infty$. Therefore, $\eqref{eq:alpha equivalence}$ holds.
\end{proof}

\begin{theorem}\label{thm:loss of L asymptotics}
Given that $s_m = \by^\top\bP\by$ in \eqref{eq:sm def} and  $r_m = \max(s_m, m)$, we have that
\begin{equation}\label{eq:loss of L asymptotics}
   \frac1{r_m \|\bx\|^2}L_m^* \overset{a.e.}{\sim}  \frac{\alpha^*}{nr_m}\mathrm{tr}\left( \bP\bS\right)
\end{equation}
under Assumptions \eqref{ass:high dimensional regime} - \eqref{ass:independence of x from E}, where $L_m^*$ is defined in \eqref{eq:loss of L finite} and $L^*: = \frac{\alpha^* \|\bx\|^2}{n}\mathrm{tr}\left( \bP\bS\right)$ is called the `asymptotic loss'.
\end{theorem}

\begin{proof}
Recalling \eqref{eq:loss of L finite},
\begin{equation}
    \begin{aligned}
        \frac1{r_m \|\bx\|^2}L_m^*  = -\alpha_m^* \left(\frac{1}{r_m}\bby^\top\bP\by\right) +\frac1{r_m} \by^\top\bP\by
        \end{aligned},
    \end{equation}
where 
\begin{equation*}
   \begin{aligned}
     &\alpha_m^* \overset{a.e.}{\sim}\alpha^*,\quad \frac1{r_m}\bby^\top\bP\by - \frac1{r_m}\by^\top \bP \by = \frac{\Delta_{2,m}}{r_m}   \overset{a.e.}{\sim} 0
   \end{aligned} 
\end{equation*}  
according to Theorem \ref{thm:alpha equivalence} and Lemma \ref{lemma:Delta2 convergence}, respectively. Therefore,
\begin{equation}
\begin{aligned}
   \frac1{r_m \|\bx\|^2}L_m^* \overset{a.e.}{\sim}  - \alpha^* \left(\frac1{r_m} \by^\top \bP\by \right)  + \frac1{r_m}\by^\top\bP\by 
   = \frac{1-\alpha^*}{r_m} \by^\top \bP\by.
\end{aligned}
\end{equation}
Recalling \eqref{eq:alpha equivalence}, we have that
\begin{equation*}
     \frac1{r_m \|\bx\|^2}L_m^* \overset{a.e.}{\sim} \frac1{r_m} \frac{\frac1{n}\mathrm{tr}\left( \bP\bS\right)\left(\by^\top\bP\by\right)}{\by^\top \bP \by + \frac1{n}\mathrm{tr}\left( \bP\bS\right)} = \frac{\alpha^*}{nr_m}\mathrm{tr}\left( \bP\bS\right). \qedhere
     \end{equation*}

\end{proof}

\begin{corollary}[Connection to constraint violation]

    Recalling \eqref{eq:cons vio bound}, for any decision vector \(\mathbf{x}\) satisfying the estimated constraints \({\mathbf A}_m^*\left(\alpha^*_m, \beta^*_m\right) \mathbf{x}\leq\mathbf b\), the violation of the true constraints satisfies
\begin{equation}
    \left\|(\mathbf A_m\mathbf{x}-\mathbf b)_+\right\|^2 
\leq
\left\|(\mathbf A^*_m \left(\alpha^*_m, \beta^*_m\right) -\mathbf A_m)\mathbf{x}\right\|^2 = L_m^*  
\end{equation}
where  $\frac1{r_m \|\bx\|^2}L_m^* \overset{a.e.}{\sim} \frac1{r_m \|\bx\|^2}L^* =  \frac{\alpha^*}{nr_m}\mathrm{tr}\left( \bP\bS\right)$ according to Theorem \ref{thm:loss of L asymptotics}.

\end{corollary}

In order to obtain the data-driven estimator for $\alpha_m^*$, we also need to find the estimator for the term  $\frac1{n}\mathrm{tr}\left(\bP\bS\right)$ appearing in the numerator of $\alpha^*$ in Theorem \ref{thm:alpha equivalence}. The following lemma establishes
consistency after normalization by $m$.
\begin{lemma}\label{lemma: trace(PS)}
    $\frac1{nm}\mathrm{tr}\left(\bP\bS\right)$ is consistently estimated by  $\frac1{nm}\mathrm{tr}\left(\bP\mathbf{S}_m\right)$, i.e.,
 \begin{equation}\label{eq:trace(PS) asymptotics}
    \left| \frac1{nm}\mathrm{tr}\left(\bP \left(\bS -\mathbf{S}_m\right)\right)\right| \xrightarrow{a.s.} 0,
 \end{equation}
 where
\begin{equation}\label{eq:def S}
    \mathbf{S}_m \coloneqq \frac1{(n-1)p}\sum\limits_{k=1}^n \left(\tilde{\mathbf{A}}^k_m - \bbA\right)\left(\tilde{\mathbf{A}}^k_m - \bbA\right)^\top.
\end{equation}
Additionally,
\begin{equation}
  \left| \frac1{nm}\mathrm{tr}\left(\bP \left(\bS -\mathbf{S}_m\right)\right)\right| = O_{a.s.}\left(m^{-\delta}\right)  
\end{equation}
for $0<\delta<\frac12-\frac{2}{4+\varepsilon}$.
\end{lemma}

\begin{proof}

Recall that $\mathbf E_m=\frac1{\sqrt n}\sum\limits_{k=1}^{n}\mathbf E_m^k.$
Substituting the noise model into the definition of \(\mathbf S_m\) in \eqref{eq:def S} gives
\begin{equation}
 \begin{aligned}   
\mathbf S_m & = \frac1{(n-1)p}\bS^{1/2}
\left(
\sum_{k=1}^n
\left(\mathbf E_m^k-\frac1{\sqrt n}\mathbf E_m\right)
\left(\mathbf E_m^k-\frac1{\sqrt n}\mathbf E_m\right)^\top
\right)\bS^{1/2} \\
& =
\frac1{(n-1)p}\bS^{1/2}
\left(
\sum\limits_{k=1}^n
\left(
\mathbf E_m^k(\mathbf E_m^k)^\top
-\frac1{\sqrt n}\mathbf E_m^k\mathbf E_m^\top
-\frac1{\sqrt n}\mathbf E_m(\mathbf E_m^k)^\top
+\frac1n\mathbf E_m\mathbf E_m^\top
\right)
\right)\bS^{1/2}\\
&=
\frac1{(n-1)p}\bS^{1/2}
\left(
\sum\limits_{k=1}^n\mathbf E_m^k(\mathbf E_m^k)^\top
-\frac1{\sqrt n}\left(\sum_{k=1}^n\mathbf E_m^k\right)\mathbf E_m^\top
-\frac1{\sqrt n}\mathbf E_m\left(\sum_{k=1}^n\mathbf E_m^k\right)^\top
+\mathbf E_m\mathbf E_m^\top
\right)\bS^{1/2}\\
&=
\frac1{(n-1)p}\bS^{1/2}
\left(
\sum\limits_{k=1}^{n}\mathbf E_m^k(\mathbf E_m^k)^\top
-\mathbf E_m\mathbf E_m^\top
\right)\bS^{1/2}.
\end{aligned}
\end{equation}
Thus,
\begin{equation}\label{eq:decompose trace(PSigma-PS)}
\begin{aligned}
\frac1{nm}\mathrm{tr}\left(\bP(\mathbf S_m-\bS)\right) =
&\frac1{n(n-1)}
\sum_{k=1}^{n}
\left(
\frac1{mp}\mathrm{tr}\left(
\bP\bS^{1/2}\mathbf E_m^k
(\mathbf E_m^k)^\top\bS^{1/2}
\right)
-\frac1m\mathrm{tr}(\bP\bS)
\right)
\\
&\quad-
\frac1{n(n-1)}
\left(
\frac1{mp}\mathrm{tr}\left(
\bP\bS^{1/2}\mathbf E_m
\mathbf E_m^\top\bS^{1/2}
\right)
-\frac1m\mathrm{tr}(\bP\bS)
\right).
\end{aligned}
\end{equation}
For $\frac1{mp}\mathrm{tr}\left(
\bP\bS^{1/2}\mathbf E_m^k
(\mathbf E_m^k)^\top\bS^{1/2}
\right)
-\frac1m\mathrm{tr}(\bP\bS)$, $k=1,\ldots, n$, expanding the trace over the columns gives
\begin{equation}\label{eq:trace(PS) decompose 1}
\begin{aligned}
   \frac1{mp}\mathrm{tr}\left(
\bP\bS^{1/2}\mathbf E_m^k
(\mathbf E_m^k)^\top\bS^{1/2}
\right)
-\frac1m\mathrm{tr}(\bP\bS) &=  \sum\limits_{j=1}^p\frac1{mp}\left(\left(\mathbf{e}_j^k\right)^\top
\bS^{1/2}\bP\bS^{1/2}\mathbf{e}_j^k
\right)
-\frac1m\mathrm{tr}(\bP\bS)\\
& = \frac1p \sum\limits_{j=1}^p \frac{\left(\left(\mathbf{e}_j^k\right)^\top
\bS^{1/2}\bP\bS^{1/2}\mathbf{e}_j^k
\right) - \mathrm{tr}(\bP\bS)}m,
\end{aligned}
\end{equation}
where $\mathbf{e}_j^k$ denotes the $j$-th column of $\mathbf{E}_m^k$. Hence,
$$
\mathbb E \left( \left(\mathbf{e}_j^k\right)^\top
\bS^{1/2}\bP\bS^{1/2}\mathbf{e}_j^k
\right)  = \mathrm{tr}\left(\bP\bS\right).
$$
Consequently,
$$\mathbb E\left(\frac1{mp}\mathrm{tr}\left(
\bP\bS^{1/2}\mathbf E_m^k
(\mathbf E_m^k)^\top\bS^{1/2}
\right)\right) = \frac1m\mathrm{tr}(\bP\bS).$$
According to Markov's inequality,
\begin{equation}\label{eq:trace(PS) markov}
\begin{aligned}
&\mathbb{P}\left(
\left|
\frac{1}{mp}\mathrm{tr}\left(
\bP\bS^{1/2}\bE^k(\bE^k)^\top\bS^{1/2}
\right)
-\frac{1}{m}\mathrm{tr}\left(\bP\bS\right)
\right|
>\frac{1}{m^\delta}
\right)
\\
\leq &
\frac{1}{
m^{2+\frac{\varepsilon}{2}
-\delta\left(2+\frac{\varepsilon}{2}\right)}
}
\mathbb{E}\left|
\frac{1}{p}\mathrm{tr}\left(
\bP\bS^{1/2}\bE^k(\bE^k)^\top\bS^{1/2}
\right)
-\mathrm{tr}\left(\bP\bS\right)
\right|^{2+\frac{\varepsilon}{2}},
\end{aligned}
\end{equation}
where
\[
\begin{aligned}
&\mathbb E\left|
\frac1{p}\mathrm{tr}\left(
\bP\bS^{1/2}\mathbf E_m^k
(\mathbf E_m^k)^\top\bS^{1/2}
\right)
-\mathrm{tr}(\bP\bS)
\right|^{2+\frac{\varepsilon}{2}} \\
= &\, \mathbb E\left| \frac1p \sum\limits_{j=1}^p \left(\left(\left(\mathbf{e}_j^k\right)^\top
\bS^{1/2}\bP\bS^{1/2}\mathbf{e}_j^k
\right) - \mathrm{tr}(\bP\bS)\right) \right|^{2+\frac{\varepsilon}{2}} \\ 
\leq &\, \frac1p \sum\limits_{j=1}^p \mathbb E\left(\left|\left(\left(\left(\mathbf{e}_j^k\right)^\top
\bS^{1/2}\bP\bS^{1/2}\mathbf{e}_j^k
\right) - \mathrm{tr}(\bP\bS)\right)\right|^{2+\frac{\varepsilon}{2}} \right)
\end{aligned}
\]
by Jensen's inequality. Proceeding as in the derivation of \eqref{eq:Delta1 inequality}, we have that
\begin{equation}
\begin{aligned}
\frac1p\sum\limits_{j=1}^p\mathbb E\left(\left|\left(\left(\mathbf{e}_j^k\right)^\top
\bS^{1/2}\bP\bS^{1/2}\mathbf{e}_j^k
\right) - \mathrm{tr}(\bP\bS)\right|^{2+\frac{\varepsilon}{2}} \right)  
&\leq   C
\left(
\left\{
\mathrm{tr}\left(
(\bP\bS)^2
\right)
\right\}^{1+\frac{\varepsilon}{4}}
+
\mathrm{tr}\left(
(\bP\bS)^{2+\frac{\varepsilon}{2}}
\right)
\right) \\
&= O\left(m^{1+\frac{\varepsilon}4}\right),
\end{aligned}
\end{equation}
where the constant \(C\) is independent of \(m,p\). Consequently, recalling \eqref{eq:trace(PS) markov}, for any
\(0<\delta<\frac12-\frac{2}{4+\varepsilon}\),
\[
\begin{aligned}
\mathbb P\left(
\left|
\frac1{mp}\mathrm{tr}\left(
\bP\bS^{1/2}\mathbf E_m^k
(\mathbf E_m^k)^\top\bS^{1/2}
\right)
-\frac1m\mathrm{tr}(\bP\bS)
\right|>m^{-\delta}
\right) = 
O\left(\frac{1}{
m^{1+\frac{\varepsilon}{4}
-\delta(2+\frac{\varepsilon}{2})}
}\right).
\end{aligned}
\]
Hence, by Lemma \ref{lemma:Borel Cantelli},
\[
\frac1{mp}\mathrm{tr}\left(
\bP\bS^{1/2}\mathbf E_m^k
(\mathbf E_m^k)^\top\bS^{1/2}
\right)
-\frac1m\mathrm{tr}(\bP\bS)
\xrightarrow{\mathrm{a.s.}}0.
\]
The same conclusion holds with \(\mathbf E_m^k\) replaced by \(\mathbf E_m\), since its entries are also independent and have mean zero, variance one, and uniformly bounded \(4+\varepsilon\) moments.

Finally, recalling \eqref{eq:decompose trace(PSigma-PS)}, we obtain
\[
\begin{aligned}
&\frac1{nm}\mathrm{tr}\left(\bP(\mathbf S_m-\bS)\right)
\\
&=
\frac1{n(n-1)}
\sum_{k=1}^{n}
\left(
\frac1{mp}\mathrm{tr}\left(
\bP\bS^{1/2}\mathbf E_m^k
(\mathbf E_m^k)^\top\bS^{1/2}
\right)
-\frac1m\mathrm{tr}(\bP\bS)
\right)
\\
&\quad-
\frac1{n(n-1)}
\left(
\frac1{mp}\mathrm{tr}\left(
\bP\bS^{1/2}\mathbf E_m
\mathbf E_m^\top\bS^{1/2}
\right)
-\frac1m\mathrm{tr}(\bP\bS)
\right)
\xrightarrow{\mathrm{a.s.}}0,
\end{aligned}
\]
given that \(n>1\) is a fixed constant. More specifically,
\begin{equation}
  \left| \frac1{nm}\mathrm{tr}\left(\bP \left(\bS -\mathbf{S}_m\right)\right)\right| = O_{a.s.}\left(m^{-\delta}\right)  
\end{equation}
for $0<\delta<\frac12-\frac{2}{4+\varepsilon}$.\qedhere

\end{proof}

\begin{theorem}\label{th:estimator of alpha}
A data-driven estimator of $\alpha_m^*$ is given by
\begin{equation}
    \widehat{\alpha}_m^* \coloneqq 1-\frac{\frac1n\mathrm{tr}\left(\bP\mathbf{S}_m\right)}{\bby^\top\bP\bby}
\end{equation}
in the sense that $ \widehat{\alpha}_m^* \overset{a.e.}{\sim} \alpha_m^*$ and $\widehat{\alpha}_m^*$ is called a `bona fide estimator' of $\alpha_m^*$. In addition, $\widehat{\alpha}_m^* \leq 1$.
\end{theorem}

\begin{proof}
Note that
\begin{equation}
        \widehat{\alpha}_m^* - \alpha^* = \frac{\frac1{n} \mathrm{tr}\left(\bP \left(\bS -\mathbf{S}_m\right)\right)}{\bby^\top\bP\bby} +o(1) = \frac{o(m)}{s_m +\Theta(m) +o(m+s_m)} + o(1) = o(1)
\end{equation}
almost surely as $m\rightarrow \infty$, where $\bby^\top\bP\bby = s_m +\Theta(m) +o(m+s_m)$  as in \eqref{eq:alpha_bonafide-alpha_oracle}. Thus, $ \widehat{\alpha}_m^* \overset{a.e.}{\sim} \alpha^*$, implying $ \widehat{\alpha}_m^* \overset{a.e.}{\sim} \alpha_m^*$. 

Next, we show that $\widehat{\alpha}_m^* \leq 1$. Given that $\bP = \bP^2$ and $\bP^\top = \bP$ by the definition of $\bP$ in \eqref{eq:P}, and the symmetric square root $\mathbf{S}^{1/2}_m$ of $\mathbf{S}_m$ exists because $\mathbf{S}_m$ is positive semidefinite, we have that
\begin{equation}
    \mathrm{tr}\left(\bP \mathbf{S}_m\right) = \mathrm{tr}\left(\bP \mathbf{S}_m \bP\right) = \mathrm{tr}\left(\left(\mathbf{S}^{1/2}_m\bP\right)^\top\left(\mathbf{S}_m^{1/2}\bP\right)\right) = \|\mathbf{S}_m^{1/2}\bP\|^2_F \geq 0.  
\end{equation}
Recall from \eqref{eq:finite oracles of alpha with yP} that 
\begin{equation}
   \bby^\top\bP\bby = \frac{\left((\bx^\top\bbA^\top\bbA\bx)(\bx^\top\bU^\top\bU\bx)-(\bx^\top\bbA^\top\bU\bx)^2\right)}{\|\bx\|^2\|\bU\bx\|^2} > 0
\end{equation}
under the linear independence between $\bbA\bx$ and $\bU\bx$. Therefore,
\begin{equation*}
   \widehat{\alpha}_m^* = 1-\frac{\frac1n\mathrm{tr}\left(\bP\mathbf{S}_m\right)}{\bby^\top\bP\bby} \leq 1- 0 = 1.  \qedhere
\end{equation*}
\end{proof}

\noindent Therefore, Theorems \ref{th:vy convergence} and \ref{th:estimator of alpha} motivate the following data-driven estimator for $\mathbf{A}_m^*(\alpha_m^*, \beta_m^*)\bx$,
\begin{equation}\label{eq:Ax estimator}
    \begin{aligned}
   \widehat{\mathbf{A}}_m^*\bx &= \left(\widehat{\alpha}_m^*\bP \bby +\widehat{\gamma}_m^* \left(\sqrt{m}\bv\right)\right)\|\bx\| \\
    &= \left(\left(1 -\frac{\frac1n\mathrm{tr}\left(\bP\mathbf{S}_m\right)}{\bby^\top\bP\bby}\right) \bP \bby + \left(\bv^\top\bby\right)\bv\right)\|\bx\|.
    \end{aligned}
\end{equation}
Substituting the definitions of $\bby$, $\bv$ in \eqref{eq:y_ybar_v_def} and $\bP$ in  $\eqref{eq:P}$ into \eqref{eq:Ax estimator}, we obtain the following expression in terms of $\bx$: 
\begin{equation}\label{eq:Ax estimator with x}
     \widehat{\mathbf{A}}_m^* \bx = \left(\widehat{\alpha}_m^* \bbA +  \widehat{\beta}_m^* \bU\right)\bx,  
\end{equation}
where
\begin{equation}
\begin{aligned}
    \widehat{\alpha}_m^* & = 1 - \frac{\|\bx\|^2}n\frac{\mathrm{tr}\left(\mathbf{S}_m\right)\left(\bx^\top\bU^\top\bU\bx\right) - \bx^\top\bU^\top \mathbf{S}_m \bU\bx} {(\bx^\top\bbA^\top\bbA\bx)(\bx^\top\bU^\top\bU\bx)-(\bx^\top\bbA^\top\bU\bx)^2 },\\
     \widehat{\beta}_m^* & \coloneqq (1-\widehat{\alpha}_m^*) \frac{\bx^\top\bbA^\top\bU\bx}{\bx^\top\bU^\top\bU\bx}.
 \end{aligned}   
\end{equation}

\begin{corollary}
    A data-driven estimator of $L_m^*$ is given by 
    \begin{equation}
        \widehat{L}_m^* := \frac{\widehat{\alpha}^*_m \|\bx\|^2}{n}\mathrm{tr}\left( \bP\mathbf{S}_m\right),
    \end{equation}
where $\widehat{L}_m^*$ is called the `estimated loss'.
\end{corollary}

\begin{remark}\label{rem:bonafide for linear dependence}
In this section, we have established the asymptotic properties for finite-dimension oracles when $\bbA\bx$ and $\bU\bx$ are linearly independent. Scenarios $1$ and $2$ in Remark \ref{rem:finite dimension oracles for linear dependence} can be treated using similar arguments. Specifically, for Scenario $1$, we obtain that
\begin{equation}
    \alpha_m^* = \frac{\bx^\top\bbA^\top\bA\bx}{\bx^\top\bbA^\top\bbA\bx} \overset{a.e.}{\sim} \widehat{\alpha}_m^*: =1 - \frac{\|\bx\|^2}n\frac{\mathrm{tr}\left(\mathbf{S}_m\right)}{\bx^\top \bbA^\top \bbA\bx} \leq 1, \quad \widehat{\beta}_m^* = 0.
\end{equation}
In Scenario $2$, we obtain that
\begin{equation}
    \alpha_m^* = 0, \quad \widehat{\beta}_m^*  \coloneqq \frac{\bx^\top\bU^\top\bbA\bx}{\bx^\top\bU^\top\bU\bx} = 0.
\end{equation}
Since $\widehat{\alpha}_m^* = \widehat{\beta}_m^* = 0$ yields the zero matrix $\widehat{\mathbf{A}}_m^* = \mathbf{0}$, we apply the trivial estimator for Scenario $2$ instead, i.e., $\widehat{\alpha}_m^* =1$, $\widehat{\beta}_m^* = 0$. 
The proofs are provided in Appendix \ref{app:proofs}.

\end{remark}

Although the `asymptotic oracle' $\alpha^*$ lies in $[0,1)$, the `bona fide estimator' $\widehat{\alpha}_m^*$ can be negative. Thus, to enforce the nonnegativity of $\widehat{\alpha}_m^*$,  we use $ \widehat{\alpha}^*: =\max\{\widehat{\alpha}_m^*, 0\}$ as our final estimator for the shrinkage coefficient $\alpha_m^*$ and note that $ \widehat{\alpha}^* \overset{a.e.}{\sim} \widehat{\alpha}_{m}^* $.  In summary, we have derived the bona fide estimators for finite-dimension oracles $\alpha_m^*$ and $\beta_m^*$ in the following cases: 
\begin{subequations}\label{eq:lqsd final bonafide estimators}

\begin{enumerate}[label=(\roman*)]
\item $\bbA\bx$ and $\bU\bx$ are linearly dependent with $\bbA\bx \neq \mathbf{0}$  (Scenario $1$ in Remark~\ref{rem:finite dimension oracles for linear dependence}), 
    \begin{equation}\label{eq:scenario 1 bona fide}
     \widehat{\alpha}^* = \max\left(1- \frac{\|\bx\|^2}n\frac{\mathrm{tr}\left(\mathbf{S}_m\right)}{\bx^\top \bbA^\top \bbA\bx}, 0\right), \quad  \widehat{\beta}^* \coloneqq 0.
\end{equation}


\item $\bbA\bx = \mathbf{0}$  (Scenarios $2$ and $3$ in Remark~\ref{rem:finite dimension oracles for linear dependence}), 
\begin{equation}
    \widehat{\alpha}^* = 1, \quad \widehat{\beta}^* \coloneqq 0.
\end{equation}
 \item $\bbA\bx$ and $\bU\bx$ are linearly independent, 
 \begin{equation}\label{eq:alpha bonafide with x}
\begin{aligned}
    \widehat{\alpha}^* & = \max\left(1 - \frac{\|\bx\|^2}n\frac{\mathrm{tr}\left(\mathbf{S}_m\right)\left(\bx^\top\bU^\top\bU\bx\right) - \bx^\top\bU^\top \mathbf{S}_m \bU\bx} {(\bx^\top\bbA^\top\bbA\bx)(\bx^\top\bU^\top\bU\bx)-(\bx^\top\bbA^\top\bU\bx)^2 }, 0\right),\\
     \widehat{\beta}^* &  \coloneqq (1-\widehat{\alpha}^*) \frac{\bx^\top\bbA^\top\bU\bx}{\bx^\top\bU^\top\bU\bx}.
 \end{aligned}   
\end{equation}

\end{enumerate}
\end{subequations}  
  Note that $\widehat{\alpha}^* \in [0,1]$ in all cases.

\section{Solving the optimization problem}\label{sec:solving}

The LQSD estimator we have derived is decision-dependent, that is, for a given decision $\bx$, the shrinkage coefficients are constructed to improve the estimation of $\mathbf{A}_m\bx$. The theoretical results in Section~\ref{Sec:Linear Shrinkage with decision variables} establish the consistency of the bona fide estimator $\widehat{\alpha}^*(\bx)$ in \eqref{eq:alpha bonafide with x} for the corresponding oracle coefficient $\alpha_m^*(\bx)$ in \eqref{eq:finite oracles of alpha and gamma with x}, provided that $\bx$ is independent of the sample used to construct the estimator. However, if the decision-dependent estimator is directly embedded in the optimization problem,
\begin{equation}\label{opt: lqsd bonafide iterative A}
    \max_{\bx \in \mathbf{X}}
    \left\{
    f\left(\mathbf{x}\right):
    \left(
    \widehat{\alpha}^*\left(\bx\right)\bar{\mathbf{A}}_m
    +
     \widehat{\beta}^*\left(\bx\right)\mathbf{U}_m
    \right)\mathbf{x}
    \le
    \mathbf{b}
    \right\},
\end{equation}
the resulting decision $\bx$ is itself a function of the observed sample
$\{\tilde{\mathbf{A}}_m^k\}_{k=1}^n$. Hence, the independence condition required by Theorem \ref{th:estimator of alpha} is no longer guaranteed.

To address this dependence, we employ a heuristic cross-fitting procedure based on sample splitting, following the general cross-fitting principle in \cite{newey2018cross} and \cite{chernozhukov2018double}. In contrast to conventional $K$-fold cross-fitting, the small sample sizes considered here allow us to aggregate over all admissible ordered splits. A preliminary decision is constructed using one subsample, while its associated shrinkage coefficients are estimated using an independent subsample. Since the preliminary decision depends only on the first subsample, it is independent of the observations used for shrinkage estimation, as required by the theoretical results in Section~\ref{Sec:Linear Shrinkage with decision variables}. To reduce the sensitivity to a particular sample partition, we repeat this construction over multiple sample splits and aggregate the resulting estimators. Specifically, partition the observations into two disjoint subsamples,
\[
    \tilde{\mathbf{A}}^{(1)}_m
    =
    \{\tilde{\mathbf{A}}_m^k: k\in I_1\},
    \qquad
    \tilde{\mathbf{A}}_m^{(2)}
    =
    \{\tilde{\mathbf{A}}_m^k: k\in I_2\},
\]
where $I_1\cup I_2 =\{1,2,\dots,n\}$, $I_1\cap I_2=\emptyset$, $|I_1|=n_1\geq 2$, and
$|I_2|=n_2\geq 2$. Thus, this procedure requires $n \geq 4$.

Using only $\tilde{\mathbf{A}}_m^{(1)}$, we first construct a preliminary decision $\bx_1$. In this work, $\bx_1$ is obtained by applying the LQS method in \cite{huang2026linear} to the first subsample:
\[
\mathbf{x}_1 =
\argmax_{\bx \in \mathbf{X}}
\left\{
f\left(\mathbf{x}\right):
\left(
\widehat{\alpha}_{\mathrm{LQS}}^*
    \left(\tilde{\mathbf{A}}_m^{(1)}\right)
\bar{\mathbf{A}}_m^{(1)}
+
\widehat{\beta}_{\mathrm{LQS}}^*
    \left(\tilde{\mathbf{A}}_m^{(1)}\right)
\mathbf{U}_m
\right)\mathbf{x}
\le
\mathbf{b}
\right\},
\]
where
\begin{subequations}
\begin{align}
\widehat{\alpha}_{\mathrm{LQS}}^*
    \left(\tilde{\mathbf{A}}_m^{(1)}\right)
&=
1-
\frac{
\frac{1}{n_1(n_1-1)}
\sum\limits_{k\in I_1}
\dotprod{
\tilde{\mathbf{A}}_{m}^{k}-\bar{\mathbf{A}}_m^{(1)}
}{
\tilde{\mathbf{A}}_{m}^{k}-\bar{\mathbf{A}}_m^{(1)}
}
\dotprod{\bU}{\bU}
}{
\dotprod{\bar{\mathbf{A}}_m^{(1)}}{\bar{\mathbf{A}}_m^{(1)}}
\dotprod{\bU}{\bU}
-
\dotprod{\bar{\mathbf{A}}_m^{(1)}}{\bU}^{2}
},
\label{hat_alpha^*}\\
\widehat{\beta}_{\mathrm{LQS}}^*
    \left(\tilde{\mathbf{A}}_m^{(1)}\right)
&=
\left(
1-\widehat{\alpha}_{\mathrm{LQS}}^*
    \left(\tilde{\mathbf{A}}_m^{(1)}\right)
\right)
\frac{
\dotprod{\bar{\mathbf{A}}_m^{(1)}}{\bU}
}{
\dotprod{\bU}{\bU}
}.
\label{hat_beta^**}
\end{align}
\end{subequations}
Here, $\bar{\mathbf{A}}_m^{(j)} = 
\frac1{n_j}\sum\limits_{k\in I_j} \tilde{\mathbf{A}}_m^k$ for $j = 1,2$, and $\dotprod{\mathbf{A}}{\mathbf{B}}:= \mathrm{tr}\left(\mathbf{A}\mathbf{B}^\top\right)$ denotes the Frobenius inner product. If multiple optimal solutions exist, we use the solution returned by the solver.

Since $\bx_1$ depends only on $\tilde{\mathbf{A}}_m^{(1)}$, it is independent of $\tilde{\mathbf{A}}_m^{(2)}$. Therefore, $\bx_1$ satisfies the independence condition required for applying the LQSD estimator to the second subsample. We compute
\[
\widehat{\alpha}^*
\left(
\bx_1, \tilde{\mathbf{A}}_m^{(2)}
\right),
\qquad
\widehat{\beta}^*
\left(
\bx_1, \tilde{\mathbf{A}}_m^{(2)}
\right),
\]
using the bona fide estimators in \eqref{eq:lqsd final bonafide estimators}, and construct the split-specific estimator
\begin{equation}\label{eq:lqsd split estimator}
\widehat{\mathbf{A}}^{2|1}_m
=
\widehat{\alpha}^*
\left(
\bx_1,\tilde{\mathbf{A}}_m^{(2)}
\right)
\bar{\mathbf{A}}_m^{(2)}
+
\widehat{\beta}^*
\left(
\bx_1,\tilde{\mathbf{A}}_m^{(2)}
\right)\mathbf{U}_m.
\end{equation}
Here, the notation $\widehat{\mathbf{A}}_m^{2|1}$ indicates that the preliminary decision is generated from the first subsample, and the estimator is then constructed using this decision together with the observations from the second subsample. 

However, relying on a single split is undesirable, particularly when the sample size is small, since both the preliminary decision and the resulting estimator may be sensitive to a particular partition. We therefore repeat the above construction over all admissible ordered splits. Let $\mathcal{S}$ denote the collection of such splits. For each
$s=(I_{s,1},I_{s,2})\in\mathcal{S}$, we obtain a preliminary decision $\bx_s$ using the observations indexed by $I_{s,1}$ and construct
\begin{equation}\label{eq:lqsd split-specific estimator}
\widehat{\mathbf{A}}_{m}^s
=
\widehat{\alpha}^*
\left(
\bx_s,\tilde{\mathbf{A}}_m^{(s,2)}
\right)
\bar{\mathbf{A}}_m^{(s,2)}
+
\widehat{\beta}^*
\left(
\bx_s,\tilde{\mathbf{A}}_m^{(s,2)}
\right)\mathbf{U}_m
\end{equation}
using the observations indexed by $I_{s,2}$. The splits are treated as ordered because the two subsamples play different roles: the first generates the preliminary decision, while the second is used to construct the corresponding decision-dependent estimator.

Finally, we aggregate the split-specific estimators to obtain the cross-fitted estimator
\begin{equation}\label{eq:lqsd cross-fitted estimator}
\widehat{\mathbf{A}}_m^{\mathrm{CF}}
=
\frac{1}{|\mathcal{S}|}
\sum_{s\in\mathcal{S}}
\widehat{\mathbf{A}}_{m}^s,
\end{equation}
and obtain the final solution by solving
\begin{equation}\label{opt:lqsd cross-fitted}
\widehat{\mathbf{x}}^{\mathrm{CF}} =
\argmax_{\bx \in \mathbf{X}}
\left\{
f\left(\mathbf{x}\right):
\widehat{\mathbf{A}}_m^{\mathrm{CF}}\mathbf{x}
\le
\mathbf{b}
\right\}.
\end{equation}

The aggregation combines the decision-dependent estimators associated with different preliminary decisions, thereby reducing sensitivity to any particular sample split. The resulting estimator can therefore be viewed as an aggregate representation of the shrinkage adjustments suggested across different sample partitions, rather than an estimator associated with a single preliminary decision. The following proposition states that when evaluated at the same decision vector, the aggregated estimator has no greater squared estimation error than the average across individual splits.

\begin{proposition}\label{th:cf loss}
   For every $\bx \in \mathbb{R}^p$, we have that
   \begin{equation} \label{eq:cf loss}
   \left\|\left(\widehat{\mathbf{A}}_m^{\mathrm{CF}} - \bA\right)\bx\right\|^2   \leq \frac1{\left|\mathcal{S}\right|}\sum\limits_{s \in \mathcal{S}} \left\| \left(\widehat{\mathbf{A}}_m^{s} - \bA\right)\bx \right\|^2  
\end{equation}
\end{proposition}
\begin{proof}
For each split $s \in \mathcal{S}$, decompose the estimation error as
\begin{equation*}
    \left(\widehat{\mathbf{A}}_m^s-\mathbf{A}_m\right)\mathbf{x}
    =
    \left(\widehat{\mathbf{A}}_m^{\mathrm{CF}}-\mathbf{A}_m\right)\mathbf{x}
    +
    \left(\widehat{\mathbf{A}}_m^s
    -\widehat{\mathbf{A}}_m^{\mathrm{CF}}\right)\mathbf{x}.
\end{equation*}
Using $\|\mathbf{u}+\mathbf{v}\|^2
=\|\mathbf{u}\|^2+2\, \mathbf{u}^{\top}\mathbf{v}+\|\mathbf{v}\|^2$,
we obtain
\begin{equation*}
\begin{aligned}
    \left\|\left(\widehat{\mathbf{A}}_m^s-\mathbf{A}_m\right)
    \mathbf{x}\right\|^2=
    \left\|\left(\widehat{\mathbf{A}}_m^{\mathrm{CF}}-\mathbf{A}_m\right)
    \mathbf{x}\right\|^2 +
    2\,\mathbf{x}^{\top}
    \left(\widehat{\mathbf{A}}_m^{\mathrm{CF}}-\mathbf{A}_m\right)^{\top}
    \left(\widehat{\mathbf{A}}_m^s
    -\widehat{\mathbf{A}}_m^{\mathrm{CF}}\right)\mathbf{x}
    +
    \left\|\left(\widehat{\mathbf{A}}_m^s
    -\widehat{\mathbf{A}}_m^{\mathrm{CF}}\right)\mathbf{x}\right\|^2.
\end{aligned}
\end{equation*}
Averaging over all splits gives
\begin{equation*}
\begin{aligned}
    \frac{1}{|\mathcal{S}|}\sum_{s\in\mathcal{S}}
    \left\|\left(\widehat{\mathbf{A}}_m^s-\mathbf{A}_m\right)
    \mathbf{x}\right\|^2&=
    \left\|\left(\widehat{\mathbf{A}}_m^{\mathrm{CF}}-\mathbf{A}_m\right)
    \mathbf{x}\right\|^2 +
    2\,\mathbf{x}^{\top}
    \left(\widehat{\mathbf{A}}_m^{\mathrm{CF}}-\mathbf{A}_m\right)^{\top}
    \underbrace{
    \left[
    \frac{1}{|\mathcal{S}|}\sum_{s\in\mathcal{S}}
    \left(\widehat{\mathbf{A}}_m^s
    -\widehat{\mathbf{A}}_m^{\mathrm{CF}}\right)
    \right]
    }_{=\mathbf{0}}
    \mathbf{x}\\ 
    &\quad+
    \frac{1}{|\mathcal{S}|}\sum_{s\in\mathcal{S}}
    \left\|\left(\widehat{\mathbf{A}}_m^s
    -\widehat{\mathbf{A}}_m^{\mathrm{CF}}\right)\mathbf{x}\right\|^2\\
    &=
    \left\|\left(\widehat{\mathbf{A}}_m^{\mathrm{CF}}-\mathbf{A}_m\right)
    \mathbf{x}\right\|^2
    +
    \frac{1}{|\mathcal{S}|}\sum_{s\in\mathcal{S}}
    \left\|\left(\widehat{\mathbf{A}}_m^s
    -\widehat{\mathbf{A}}_m^{\mathrm{CF}}\right)\mathbf{x}\right\|^2.
\end{aligned}
\end{equation*}
Thus, \eqref{eq:cf loss} holds.
\end{proof}

\begin{remark}\label{re:splitting n}

    According to the cross-fitting procedure, one way to decide $n_1$ and $n_2$ is that
\[
n_1=\left\lfloor\frac{n}{2}\right\rfloor,
\qquad
n_2=\left\lceil\frac{n}{2}\right\rceil,
\]
where $\lfloor\cdot\rfloor$ and $\lceil\cdot\rceil$ denote
the floor and ceiling functions, respectively. We use approximately equal subsample sizes to avoid a disproportionately small sample for one of the subsamples. This allocation maximizes the size of the smaller subsample.
\end{remark}

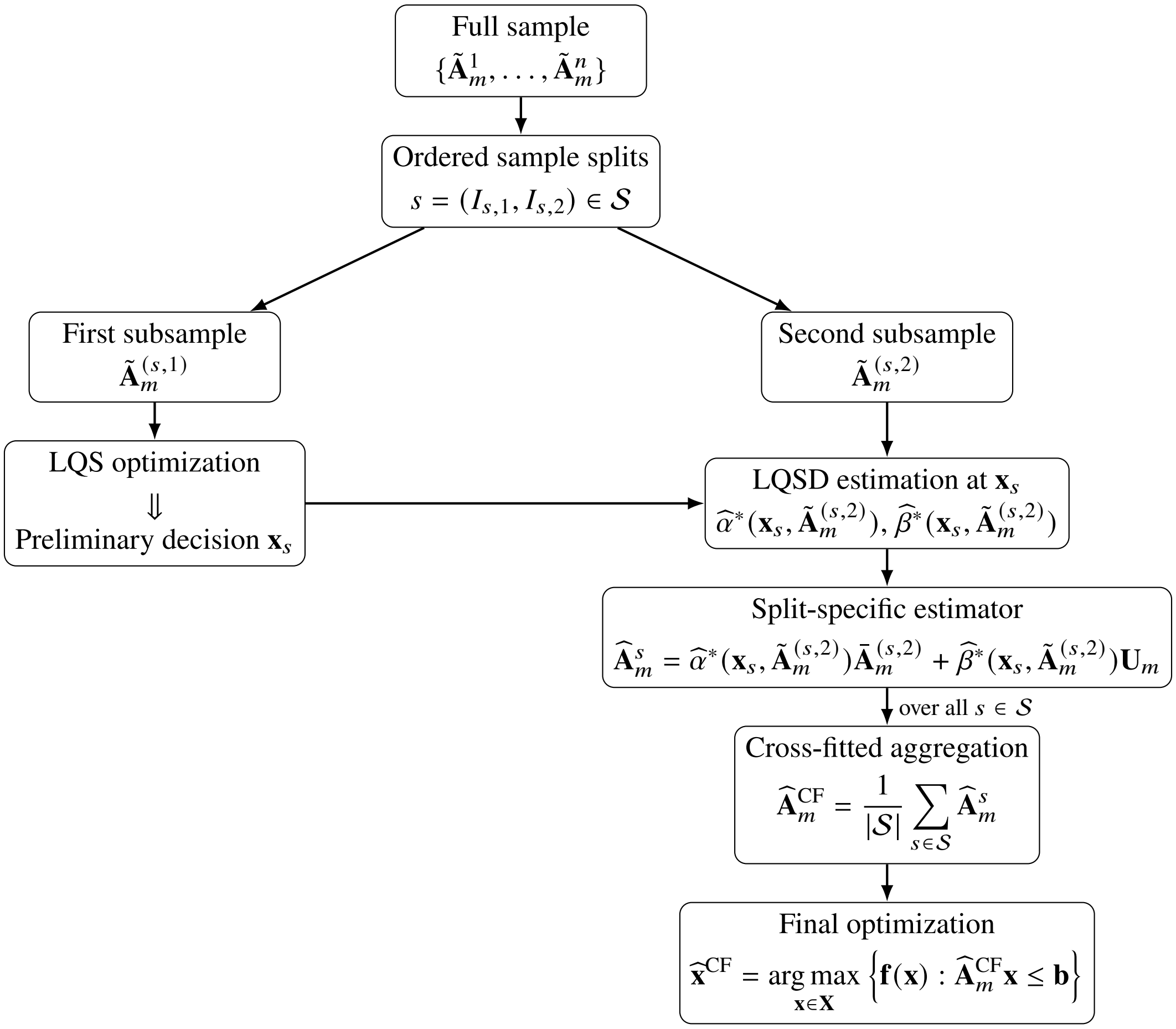
\begin{figure}[H]
\centering

\begin{tikzpicture}[
    node distance=0.45cm and 1.1cm,
    box/.style={
        draw,
        rounded corners,
        align=center,
        minimum height=0.9cm,
        minimum width=3.0cm,
        font=\small
    },
    arrow/.style={
        -{Latex[length=2mm]},
        thick
    }
]

\node[box] (sample) {
Full sample\\
$\{\tilde{\mathbf A}_m^1,\ldots,\tilde{\mathbf A}_m^n\}$
};

\node[box, below=of sample] (split) {
Ordered sample splits\\
$s=(I_{s,1},I_{s,2})\in\mathcal S$
};

\node[box, below left=1.0cm and 1.2cm of split] (train) {
First subsample\\
$\tilde{\mathbf A}_m^{(s,1)}$
};

\node[box, below right=1.0cm and 1.2cm of split] (estimate) {
Second subsample\\
$\tilde{\mathbf A}_m^{(s,2)}$
};

\node[box, below=of train] (xs) {
LQS optimization\\
$\Downarrow$\\[-1mm]
Preliminary decision $\mathbf x_s$
};

\node[box] (coeff) at (estimate |- xs) {
LQSD estimation at $\mathbf x_s$\\
$\widehat{\alpha}^*(\mathbf x_s,
\tilde{\mathbf A}_m^{(s,2)})$,
$\widehat{\beta}^*(\mathbf x_s,
\tilde{\mathbf A}_m^{(s,2)})$
};

\node[box, below=of coeff] (As) {
Split-specific estimator\\[1mm]
$\widehat{\mathbf A}_{m}^s
=
\widehat{\alpha}^*(\mathbf x_s,
\tilde{\mathbf A}_m^{(s,2)})\bar{\mathbf A}_m^{(s,2)}
+
\widehat{\beta}^*(\mathbf x_s,
\tilde{\mathbf A}_m^{(s,2)})\mathbf{U}_m$
};

\node[box, below=of As] (average) {
Cross-fitted aggregation\\[1mm]
$\displaystyle
\widehat{\mathbf A}_m^{\mathrm{CF}}
=
\frac{1}{|\mathcal S|}
\sum_{s\in\mathcal S}
\widehat{\mathbf A}_m^s$
};

\node[box, below=of average] (final) {
Final optimization\\[1mm]
$\displaystyle
\widehat{\mathbf x}^{\mathrm{CF}}
=
\argmax_{\mathbf x \in \mathbf{X}}
\left\{
\mathbf f(\mathbf x):
\widehat{\mathbf A}_m^{\mathrm{CF}}\mathbf x
\leq\mathbf b
\right\}$
};

\draw[arrow] (sample) -- (split);
\draw[arrow] (split) -- (train);
\draw[arrow] (split) -- (estimate);

\draw[arrow] (train) -- (xs);

\draw[arrow] (estimate) -- (coeff);
\draw[arrow] (xs.east) -- (coeff.west);

\draw[arrow] (coeff.south) -- (As.north);
\draw[arrow] (As) -- node[right, font=\scriptsize]{
over all $s\in\mathcal S$
} (average);

\draw[arrow] (average) -- (final);

\end{tikzpicture}

\caption{
Heuristic cross-fitting procedure for the LQSD method.}
\label{fig:lqsd_crossfitting}
\end{figure}

\section{Computational results}\label{Sec:Simulation}



In this section, we evaluate the performance of the proposed LQSD method through numerical experiments. We consider an optimization problem of the form 
\begin{equation}\label{random problem model}
     \max\limits_{\mathbf{x} \in \mathbf{X}}\{\mathbf{c}^\top \mathbf{x}:\, \mathbf{A}_m  \mathbf{x}\leq \mathbf{b} \},
\end{equation}
where the objective coefficient vector $\mathbf{c}$ and the right-hand side vector $\mathbf{b}$ are known, while the true parameter matrix $\mathbf{A}_m$ is unknown. Instead, we observe a small sample of noisy matrices: $\{\tilde{\mathbf{A}}_m^1, \tilde{\mathbf{A}}_m^2, \dots, \tilde{\mathbf{A}}_m^n\}$.  We focus on the continuous decision space $\mathbf{X} = [0,\infty)^p$, the nonnegative integer decision space $\mathbf{X} = \left\{0,1,2,\dots\right\}^p$ and the binary decision space $\mathbf{X} = \{0,1\}^p$. All computations were performed using Python 3.13.12 on the DelftBlue high-performance computing cluster at Delft University of Technology. We used Gurobi 12.0.3 to solve the optimization problems. 

\subsection{Methods compared and data generation procedure}\label{sec: methods and data generating}
We describe the three methods considered in our numerical experiments and then present the data generation procedure. 
\paragraph{Nominal method.}
The nominal method replaces the unknown constraint matrix $\bA$ with its sample average. The resulting optimization problem is
\begin{equation}
    \max\limits_{\mathbf{x} \in \mathbf{X}}\{\mathbf{c}^\top \mathbf{x}:\, \bbA  \mathbf{x}\leq \mathbf{b}\},
\end{equation}
where $\bbA:= \frac1n\sum\limits_{k=1}^n \tilde{\mathbf{A}}_m^k$  is the empirical average of the observed sample. 

\paragraph{LQS.}  The LQS method introduced in \cite{huang2026linear} uses a linear quasi-shrinkage method by estimating the constraint matrix as a whole. The optimization problem is given by
\begin{equation}
    \max\limits_{\mathbf{x} \in \mathbf{X}}\{\mathbf{c}^\top \mathbf{x}:\, \left(\widehat{\alpha}^*_{\mathrm{LQS}}\bar{\mathbf{A}}_m +\widehat{\beta}^*_{\mathrm{LQS}}\bU\right) \mathbf{x}\leq \mathbf{b}\},
\end{equation}
where the estimators $\widehat{\alpha}^*_{\mathrm{LQS}}$ and $\widehat{\beta}^*_{\mathrm{LQS}}$ are given by 
\begin{subequations}
\begin{align}
 \widehat{\alpha}^*_{\mathrm{LQS}}
&=   1 - \frac{ 
\frac{1}{n(n - 1)} \sum\limits_{k=1}^n \dotprod{\tbA - \bbA}{\tbA - \bbA}  \dotprod{\bU}{\bU} 
}{
\dotprod{\bbA}{\bbA} \dotprod{\bU}{\bU} - \dotprod{\bbA}{\bU}^2
}
\label{lqs:hat_alpha^*}, \\
    \widehat{\beta}^*_{\mathrm{LQS}} & = (1 - \widehat{\alpha}^*_{\mathrm{LQS}}) \frac{ \dotprod{\bbA}{\bU} }{ \dotprod{\bU}{\bU} } \label{lqs:hat_beta^**}.
\end{align}
\end{subequations}

\paragraph{LQSD with bona fide estimators.}
We next consider the proposed linear quasi-shrinkage method tailored to a given decision vector and solve
\begin{equation}\label{eq:simulation shrinkage model}
    \max\limits_{\bx \in \mathbf{X}}\{\mathbf{c}^\top\bx: \widehat{\mathbf{A}}_m^{\mathrm{CF}} \bx  \leq \mathbf{b}\},
\end{equation}
where $\widehat{\mathbf{A}}_m^{\mathrm{CF}}$ is defined in \eqref{eq:lqsd cross-fitted estimator}, constructed using the heuristic cross-fitting procedure described in Section \ref{sec:solving}.   


\vspace{1em}

We consider several dimension pairs ($m,p$) under different scenarios. For all dimension pairs $(m,p)$, the entries of the true parameter matrix $\mathbf{A}_m$ and the objective coefficient vector $\mathbf{c}$ are drawn independently from a discrete uniform distribution $\mathrm{U}\{5,6,7,8,9, 10\}$, using seed $200$. The entries of the right-hand side vector $\mathbf{b}$ are drawn independently from $\frac{p}2 \cdot \mathrm{U}\{5,6,7,8,9, 10\}$, where the scaling $p/2$ is to ensure that the right-hand sides scale proportionally with $p$ so that the feasible region remains sufficiently large as the number of variables $p$ increases. We generate $n=4$ noisy observations of $\bA$ by adding noise independently across all entries and observations, with each noise entry drawn uniformly from $\mathrm{U}\{-3,-2,-1, 0,1,2,3\}$. For the cross-fitting procedure described in Section~\ref{sec:solving}, we consider all admissible ordered splits of each sample into two subsamples of size $n_1 = n_2 =2$. We use equal-sized subsamples to balance the data available for constructing the preliminary decision and estimating the shrinkage coefficients as explained in Remark \ref{re:splitting n}. With four observations, this is also the only admissible allocation, since both stages require at least two observations. We take $\bU$ as the matrix of all ones throughout the simulations, which is well suited to the present setting, where the true matrix entries are independently drawn from the same distribution.

\subsection{Performance evaluation}
 We first describe the evaluation procedure and then present the corresponding numerical results for the continuous decision space $\mathbf{X} =[0, \infty)^p$, integer decision space $\mathbf{X} = \left\{0,1,2,\dots\right\}^p$ and binary decision space $\mathbf{X} = \{0,1\}^p$. For the continuous case with $\mathbf{X}=[0,\infty)^p$, we consider $m =500$ with $p$ varying from $100$ to $1500$ in steps of $200$. We then investigate how the methods perform as $m$ and $p$ increase together at fixed ratios $m/p \in \{0.2, 0.5, 1, 1.5\}$, with $p$ varying from $200$ to $1200$ in steps of $200$.  For the integer case with $\mathbf{X}=\{0,1,2, \dots\}^p$ and the binary case with $\mathbf{X}=\{0,1\}^p$, we consider $m =100$ with $p$ varying from $50$ to $300$ in steps of $50$ and we also investigate the performance of the methods at fixed ratios $m/p \in \{0.2, 0.5, 1, 1.5\}$ with different ranges of $p$ to ensure that $m$ is large enough while maintaining a low computational cost of the discrete optimization problems.

We take the following metrics to assess the performance for each sample.
\begin{enumerate}
     \item {\bf Relative objective value:} Computed by subtracting the true optimal objective value from the objective value obtained by a given method, then dividing this difference by the true optimal objective value. Positive and negative values indicate objective values above and below the true optimum, respectively.
    \item {\bf Ratio of violated constraints:} Computed by dividing the number of violated constraints by the total number of constraints $m$.
    \item {\bf Magnitude of constraint violation per violated constraint:} Measured by the average violation across all violated constraints, computed by summing the amount by which each violated constraint is violated and dividing by the total number of violated constraints. This metric is set to zero when no constraints are violated.
    \item {\bf Magnitude of constraint violation per constraint:} Measured by the average violation across all constraints, computed by summing the amount by which each violated constraint is violated and dividing by the total number of constraints.
\end{enumerate}
For each dimension pair $(m,p)$, we generate $50$ independent samples in the way described in Section \ref{sec: methods and data generating}, using random seeds $0, 1, \ldots,49$, respectively. All continuous instances are solved to optimality within $1.5$ seconds. For integer and binary problems, each optimization problem is solved with a time limit of $1500$ seconds. If no solution with a relative MIP gap below $1\%$ is obtained within these time limits, we regenerate the sample using its original seed plus $200$. We repeat this until a solution with a relative gap below $1\%$ is found. All binary instances are solved to optimality within the specified time limits without regenerating. For some integer instances, however, the solver finds a feasible solution with a relative MIP gap below $1\%$ without establishing optimality. These instances are excluded from the numerical analysis rather than regenerated to avoid even small optimization errors affecting the comparison between methods, and all three methods are evaluated on the same set of retained samples for each dimension pair. Thus, the number of retained samples may be smaller than $50$ for some dimension pairs. For each dimension pair $(m,p)$, we report the average performance
metrics over the retained samples. We compare the nominal (blue), LQS (orange), and
LQSD (green) methods in figures.

\begin{figure}[!ht]
 \centering
\includegraphics[width=1\textwidth]{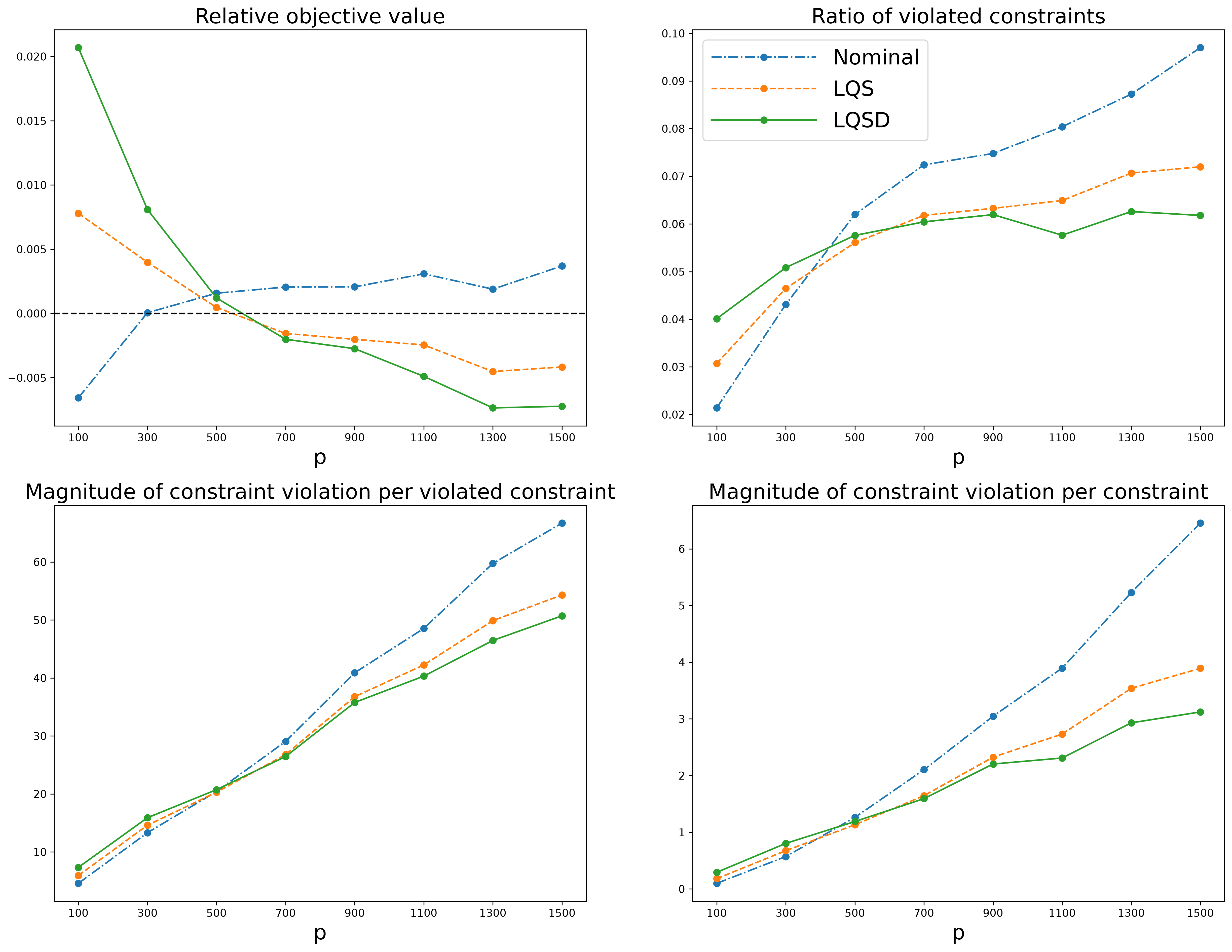}
\caption{Performance, $\mathbf{X} =[0,\infty)^p$, $m=500$}
\label{fig:con_dis_uni_s2_m500}
\end{figure}

The results for the continuous case $\mathbf{X}=[0,\infty)^p$ with $m=500$ presented in Figure \ref{fig:con_dis_uni_s2_m500} lead to the following observations:
\begin{enumerate}
    \item For fixed $m$, as the number of variables $p$ increases, the ratio of violated constraints and the magnitude of constraint violation both per violated constraint and per constraint tend to increase for all methods. These increases are more substantial for the nominal method than for the LQS and LQSD methods. This pattern suggests that the impact of the estimation error on constraint violation becomes more evident as $p$ increases. Regarding relative objective values, the LQS and LQSD methods shift from positive to negative values while remaining relatively close to zero, whereas the nominal method shifts from negative to positive as $p$ increases.
    \item For small numbers of variables $p$, particularly $p=100$ and $p=300$, corresponding to larger ratios $m/p$, the nominal method outperforms the LQS method, which in turn outperforms the LQSD method, in terms of relative objective value, ratio of violated constraints and magnitude of constraint violation for both per violated constraint and per constraint. For $p > 500$, corresponding to smaller ratios $m/p$, the ordering changes. The LQSD method achieves the lowest ratio of violated constraints and the smallest magnitude of constraint violation under both measures, followed by the LQS method and the nominal method. However, the LQS method yields a better relative objective value than the LQSD method in this regime. 
\end{enumerate}

\begin{figure}[!ht]
 \centering
\includegraphics[width=1\textwidth]{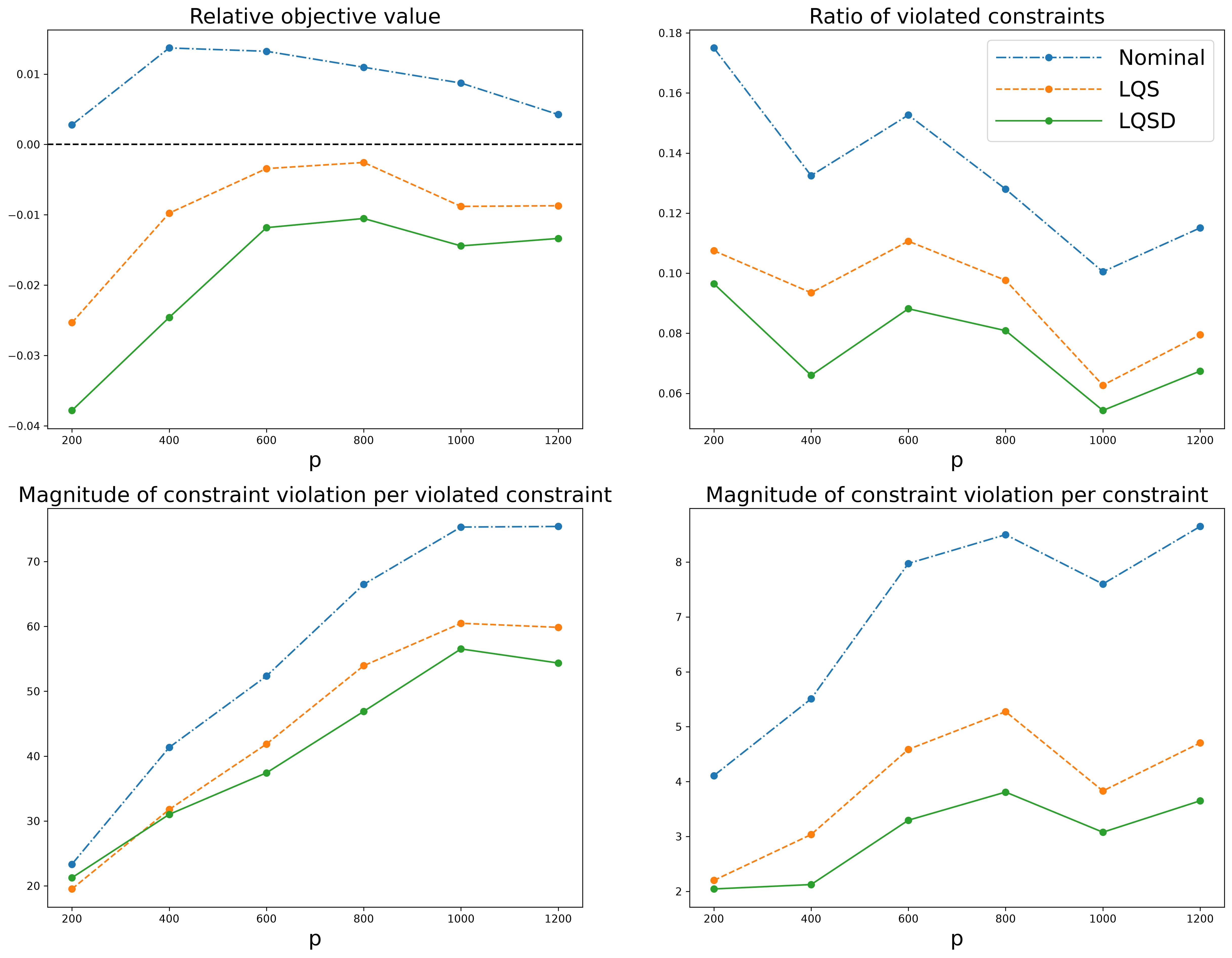}
\caption{Performance, $\mathbf{X} =[0,\infty)^p$, $m/p=0.2$}
\label{fig:con_dis_uni_s2_c02}
\end{figure}

\begin{figure}[!ht]
 \centering
\includegraphics[width=1\textwidth]{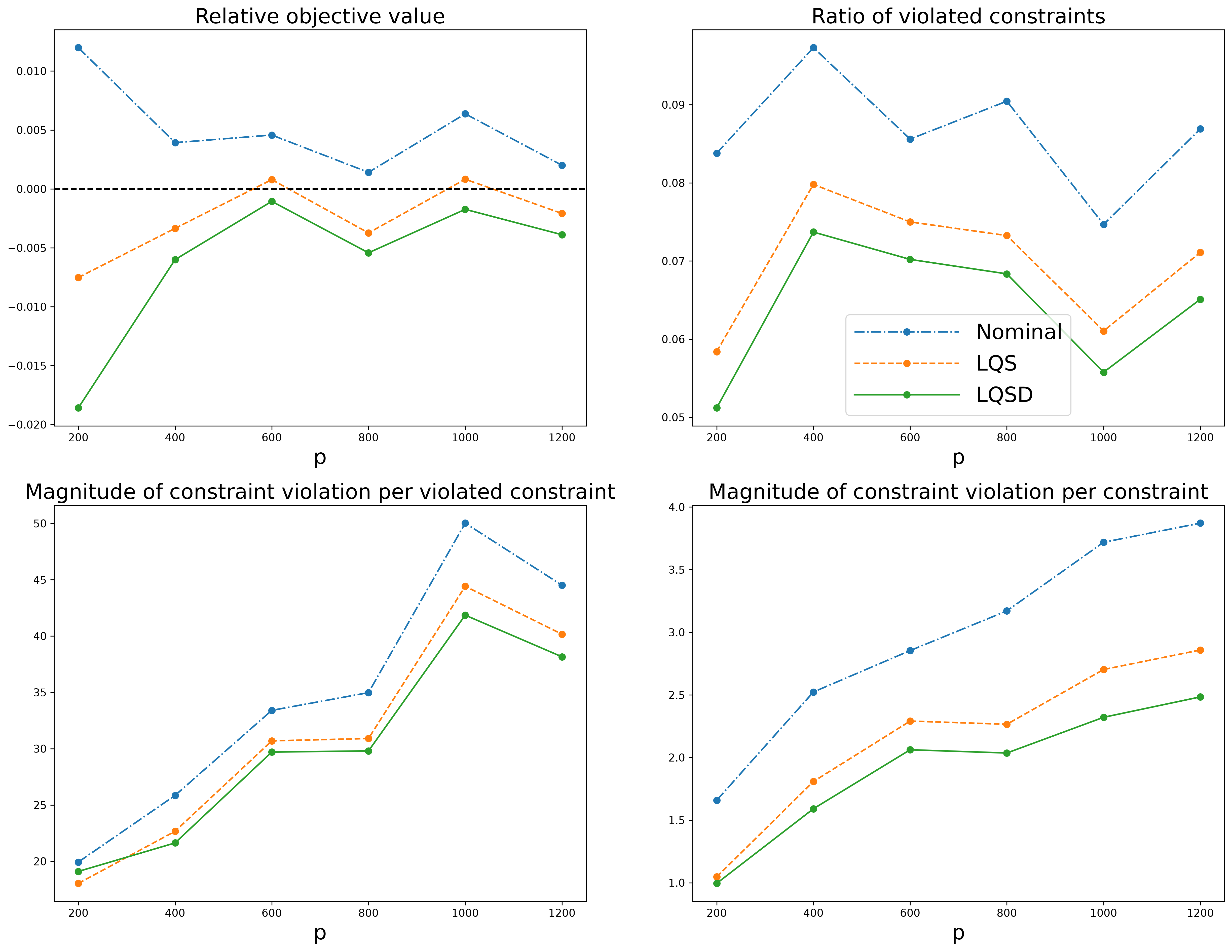}
\caption{Performance, $\mathbf{X} =[0,\infty)^p$, $m/p=0.5$}
\label{fig:con_dis_uni_s2_c05}
\end{figure}

\begin{figure}[!ht]
 \centering
\includegraphics[width=0.8\textwidth, height =10cm]{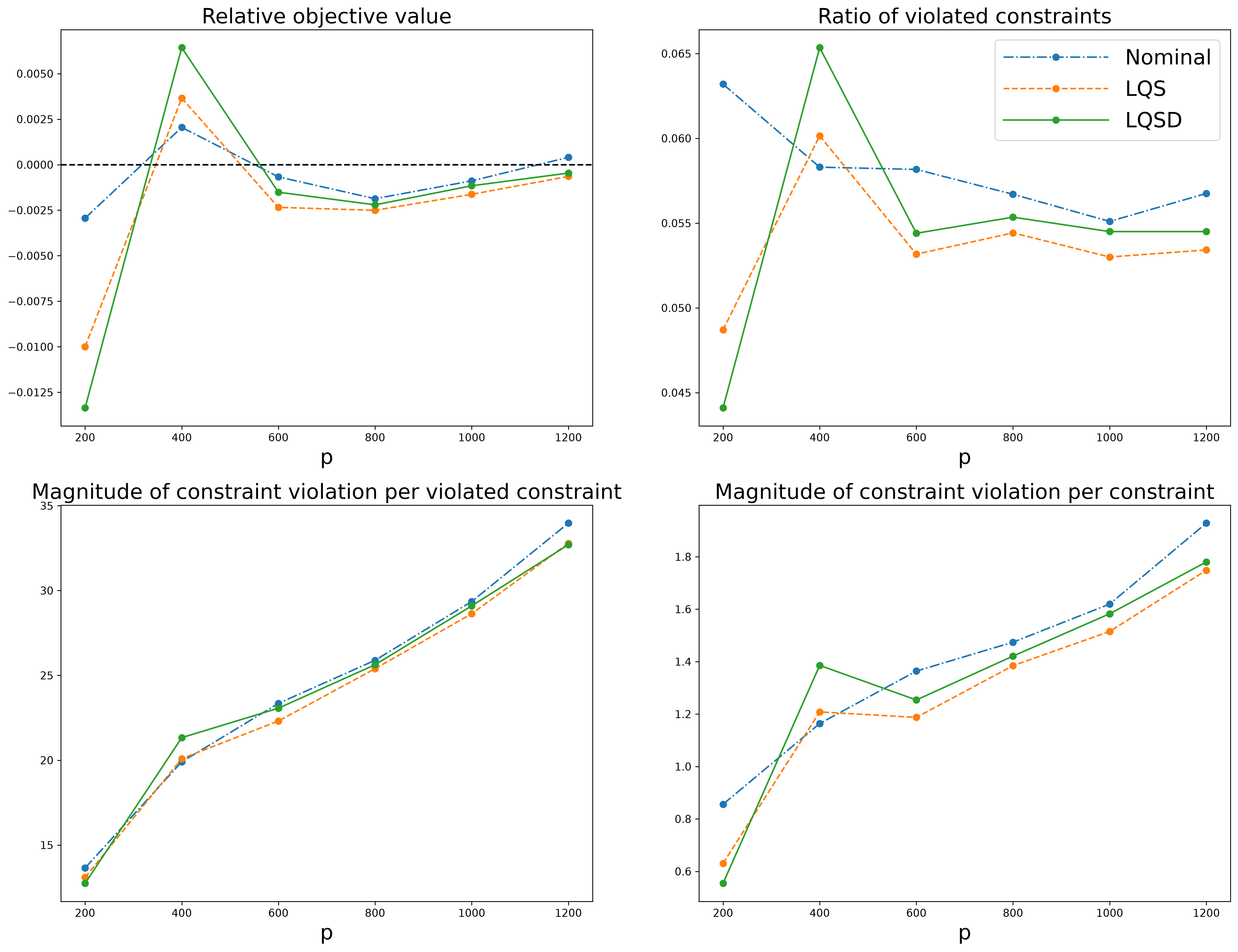}
\caption{Performance, $\mathbf{X} =[0,\infty)^p$, $m/p=1$}
\label{fig:con_dis_uni_s2_c1}
\end{figure}

\begin{figure}[!ht]
 \centering
\includegraphics[width=0.8\textwidth, height =10cm]{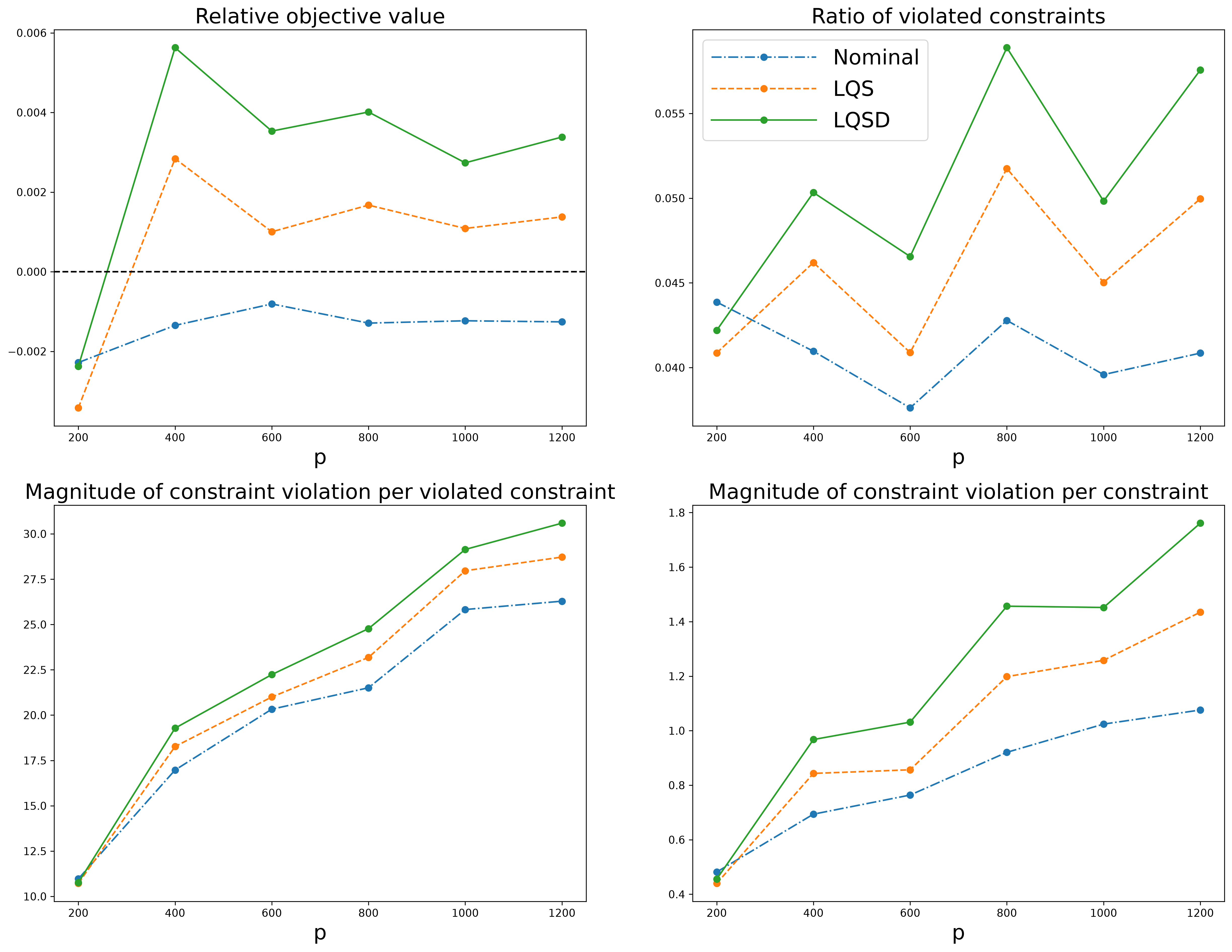}
\caption{Performance, $\mathbf{X} =[0,\infty)^p$, $m/p=1.5$}
\label{fig:con_dis_uni_s2_c15}
\end{figure}

To further examine the relationship between the ratio $m/p$ and the performance for continuous problems, we present Figures \ref{fig:con_dis_uni_s2_c02},  \ref{fig:con_dis_uni_s2_c05}, \ref{fig:con_dis_uni_s2_c1} and \ref{fig:con_dis_uni_s2_c15} for $m/p  \in \{0.2, 0.5, 1, 1.5\}$, respectively. The results show that, for smaller ratios $m/p \in \{0.2, 0.5\}$, the LQSD method in general outperforms the LQS and nominal methods in terms of ratio of violated constraints and magnitude of constraint violation per violated constraint and per constraint. The exception occurs at $p=200$ for both $m/p =0.2$ and $0.5$, where the LQS method achieves a lower magnitude of violation per violated constraint. When $m/p =1$,  the advantage of the LQSD method over the LQS method becomes less consistent, although the LQSD method still achieves the lowest ratio of violated constraints and magnitude of constraint violation at $p=200$. At $m=p=400$, the nominal method has lower constraint violation and an objective value closer to the true optimum than both shrinkage methods. For the larger dimensions considered, both shrinkage methods improve constraint violation compared to the nominal method, with the LQS method generally achieving lower constraint violation than the LQSD method. When $m/p = 1.5$ (see Figure \ref{fig:con_dis_uni_s2_c15}), the nominal method achieves the lowest constraint violation for $p \neq 200$, whereas both shrinkage methods achieve lower constraint violation at $p=200$.

\begin{figure}[!ht]
 \centering
\includegraphics[width=0.8\textwidth, height =10cm]{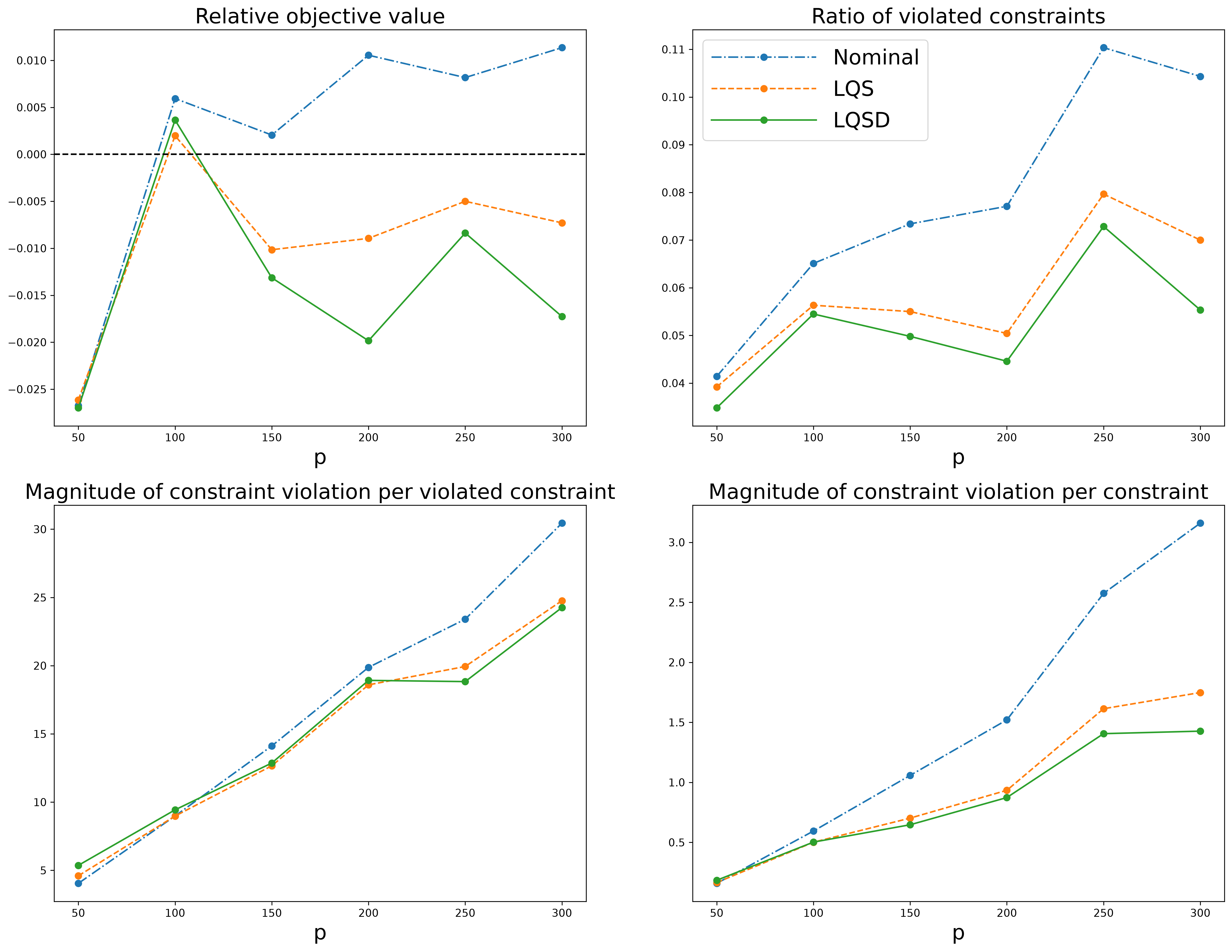}
\caption{Performance, $\mathbf{X} =\{0,1,2,\dots\}^p$, $m=100$}
\label{fig:int_dis_uni_s2_m100}
\end{figure}

Regarding integer problems, Figure \ref{fig:int_dis_uni_s2_m100} presents the results for $m=100$ and $p$ varying from $50$ to $300$ in steps of $50$. Of the $50$ samples generated using the original seeds for each dimension pair, $50$, $49$, $50$, $48$, $28$, and $30$ are solved to optimality within the specified time limits for $p=50,100,150,200,250,$ and $300$, respectively. The remaining samples yield feasible solutions with relative optimality gaps below $1\%$ and are excluded from the numerical analysis. The results show several similarities to those for the continuous case. Compared with the nominal method, both shrinkage methods reduce the ratio of violated constraints at every displayed dimension and yield a lower magnitude of constraint violation per
constraint for $p\geq100$. Moreover, the LQSD method achieves the lowest ratio of violated constraints at every displayed dimension and generally yields the smallest magnitude of constraint violation per constraint. However, the ranking differs when considering constraint violation per violated constraint: the nominal method achieves the lowest value at $p=50$, the LQS method at $p=100,150,200$, and the LQSD method at $p=250,300$. 
In addition, even when $p$ is small, the LQSD method still achieves a lower ratio of violated constraints than the LQS and nominal methods, which is not observed for the continuous case at small $p$. The results at different fixed ratios for the integer case also show similarities to those for the continuous case, although the advantages of the LQSD method remain more apparent in integer instances with $m/p=1$. Those results are presented in Figures \ref{fig:int_dis_uni_s2_c02}, \ref{fig:int_dis_uni_s2_c05}, \ref{fig:int_dis_uni_s2_c1} and \ref{fig:int_dis_uni_s2_c15} in Appendix \ref{app:figures}. Table \ref{tab:retained_samples} reports the number and percentage of samples retained for each dimension pair in the integer experiments with fixed ratios $m/p$.

\begin{figure}[!ht]
 \centering
\includegraphics[width=0.8\textwidth, height =10cm]{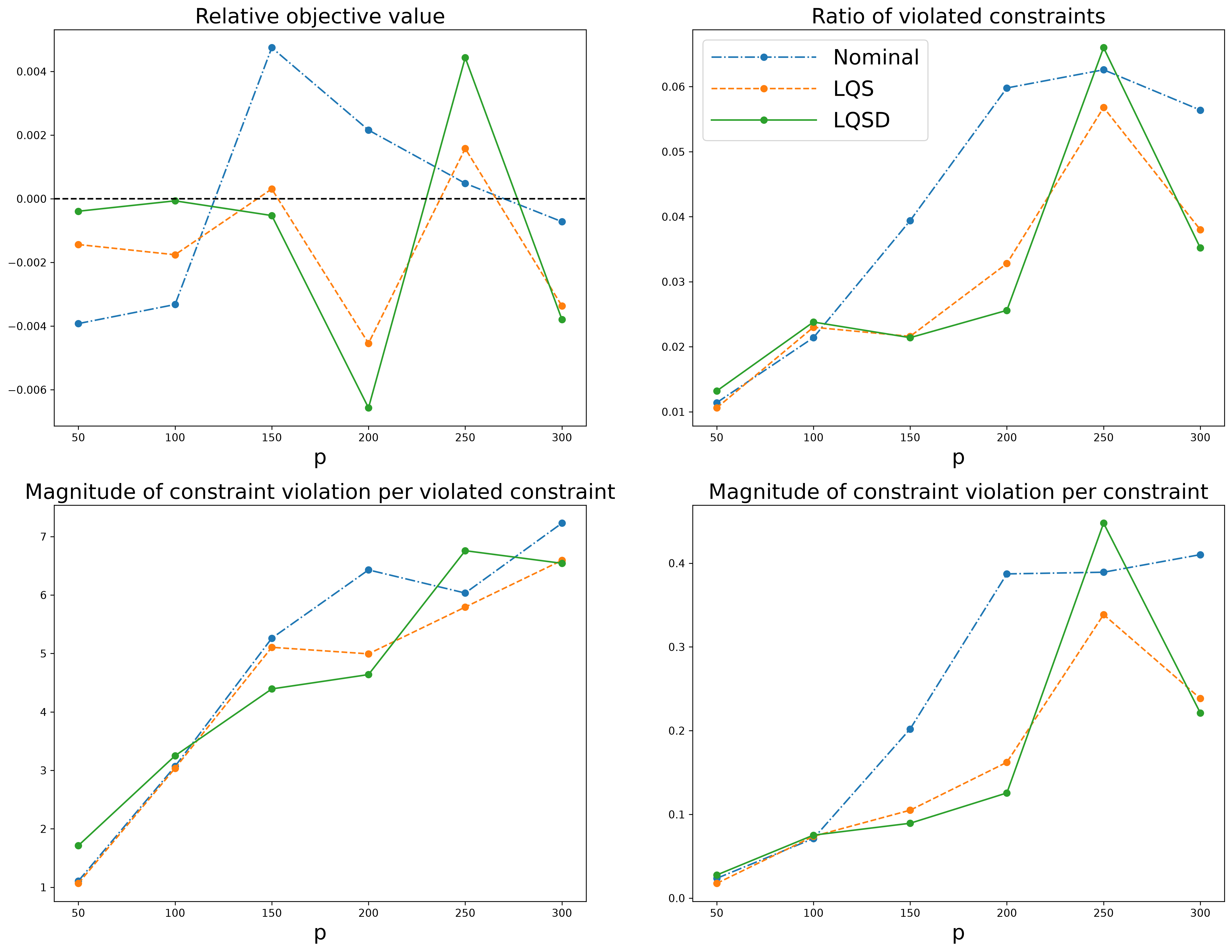}
\caption{Performance, $\mathbf{X} =\{0,1\}^p$, $m=100$}
\label{fig:bi_dis_uni_s2_m100}
\end{figure}

For the binary case with $\mathbf{X} = \{0,1\}^p$, the results for $m=100$ and $p$ varying from $50$ to $300$ in steps of $50$ are presented in Figure \ref{fig:bi_dis_uni_s2_m100}. They show some similarities to the integer case, although the advantage of the LQSD method is less consistent. A notable exception occurs at $p=250$, where the LQSD method yields the highest relative objective value, ratio of violated constraints and magnitude of constraint violation for both per violated constraint and per constraint. The results for different fixed ratios $m/p$ also show that for smaller ratios $m/p \in \{0.2, 0.5\}$, both the LQS and LQSD methods reduce the ratio of violated constraints and the magnitude of constraint violation per constraint in general over the nominal method, whereas the advantage of the LQSD method over the LQS method exhibits a less regular pattern. For larger ratios $m/p \in \{1, 1.5\}$, the results exhibit a pattern similar to that of the continuous and integer cases. These results are presented in Figures \ref{fig:bi_dis_uni_s2_c02}, \ref{fig:bi_dis_uni_s2_c05}, \ref{fig:bi_dis_uni_s2_c1} and \ref{fig:bi_dis_uni_s2_c15} in Appendix \ref{app:figures}.

Regarding the computational complexity, the nominal and LQS methods each require solving a single optimization problem, whereas the LQSD method involves solving multiple optimization problems through its cross-fitting procedure. With four observations divided into two equal-sized subsamples, there are six admissible ordered splits, each requiring solving a preliminary optimization problem based on the LQS method. One additional optimization problem is then solved using the aggregated matrix. Thus, the LQSD method requires solving seven optimization problems per sample and is expected to be more time-consuming than the nominal and LQS methods. 


Additionally, Tables \ref{tab:con_alpha_comparison}, \ref{tab:int_alpha_comparison} and \ref{tab:bi_alpha_comparison} report the average estimated shrinkage coefficients  $\hat{\alpha}_m^*$ for the LQS and LQSD methods with the average standard deviation across the LQSD splits, for continuous, integer and binary cases, respectively. The LQSD method consistently yields a smaller shrinkage coefficient $\hat{\alpha}_m^*$ for the sample average matrix than the LQS method, but achieves lower constraint violations only for sufficiently large $p$, suggesting that smaller values of $\hat{\alpha}_m^*$ alone do not explain its performance advantage. Moreover, the small average standard deviations of the LQSD coefficients $\hat{\alpha}_m^*$ in all three considered cases indicate relatively little variation across splits. We also considered an alternative aggregation procedure, in which we first average the estimated shrinkage coefficients across splits. Denoting these averages by $\bar{\alpha}_m^*$ and $\bar{\beta}_m^*$, we construct the estimator $\bar{\alpha}_m^* \bbA + \bar{\beta}_m^* \bU$, where $\bbA$ is the full-sample mean. This procedure yields numerical results that are nearly identical to the original LQSD procedure, which averages the matrix estimators across splits.

In conclusion, the computational results demonstrate the benefits of the LQSD method for continuous and integer problems, particularly at small ratios $m/p$, where it generally reduces the ratio of violated constraints and the magnitude of constraint violation compared to the LQS and nominal methods. For continuous problems, this advantage becomes less consistent at $m/p=1$ and can reverse at $m/p=1.5$. For integer problems, the benefits extend to several configurations at $m/p=1$, although the improvements are not uniform across configurations and metrics. For binary problems, the LQSD method improves performance in some configurations but does not exhibit a consistent advantage over the LQS method. These findings highlight the value of tailoring shrinkage estimation to a given decision, particularly for continuous and integer problems with small ratios $m/p$.

\section{Conclusion}\label{Sec:Conclusion}
In this paper, we develop a linear quasi-shrinkage method incorporating decision variables for high-dimensional optimization with a large number of linear constraints, where the parameters are estimated from a limited number of noisy samples. We derive data-driven estimators for the shrinkage coefficients and establish their asymptotic properties under independence between the decision vector and the noise. A heuristic cross-fitting procedure is implemented to separate the observations used to obtain preliminary decisions from those used to estimate the corresponding shrinkage coefficients, preserving the independence required for coefficient estimation.

Numerical experiments on continuous, integer and binary problems illustrate the benefits and limitations of the proposed method.  For continuous and integer problems, the LQSD method generally reduces the ratio of violated constraints and the magnitude of constraint violation compared to the LQS and nominal methods when the ratio of the number of constraints and the number of variables is small. These improvements are often accompanied by larger deviations from the true optimal objective value, reflecting a trade-off between objective performance and constraint violation. As this ratio increases, the advantage of the LQSD method becomes less consistent and can reverse. For binary problems, the LQSD method improves performance in some configurations but does not consistently outperform the LQS method even for small ratios of the number of constraints and the number of variables. Overall, these findings indicate that incorporating the decision vector into shrinkage estimation can reduce constraint violations in high-dimensional optimization with limited observations, particularly for continuous and integer problems with small ratios of the number of constraints and the number of variables, but its advantage is less consistent for binary problems.

\subsection*{Use of generative artificial intelligence}

During the preparation of this manuscript, the authors used ChatGPT
(OpenAI, GPT-6.2 Astra) to identify typographical and grammatical
errors and to assist in checking the mathematical formulations and
derivations. The tool was instructed to flag potential errors,
inconsistencies in notation, and gaps in mathematical arguments.
The authors reviewed its suggestions and made revisions where
appropriate. The authors take full responsibility for the accuracy
and integrity of the manuscript.

\newpage
\bibliographystyle{informs2014}
\bibliography{ref}

\begin{thebibliography}{30}
\providecommand{\natexlab}[1]{#1}
\providecommand{\url}[1]{\texttt{#1}}
\providecommand{\urlprefix}{URL }

\bibitem[{Bai \protect\BIBand{} Silverstein(2010)}]{bai2010spectral}
Bai Z, Silverstein JW (2010) \emph{Spectral analysis of large dimensional random matrices}, volume~20 (Springer).

\bibitem[{Ben-Tal \protect\BIBand{} Nemirovski(2000)}]{ben2000robust}
Ben-Tal A, Nemirovski A (2000) Robust solutions of linear programming problems contaminated with uncertain data. \emph{Math. Program.} 88:411--424.

\bibitem[{Ben-Tal \protect\BIBand{} Nemirovski(2009)}]{ben2009safe}
Ben-Tal A, Nemirovski A (2009) On safe tractable approximations of chance-constrained linear matrix inequalities. \emph{Math. Oper. Res.} 34(1):1--25.

\bibitem[{Bertsimas et~al.(2018)Bertsimas, Gupta, \protect\BIBand{} Kallus}]{bertsimas2018data}
Bertsimas D, Gupta V, Kallus N (2018) Data-driven robust optimization. \emph{Math. Program.} 167(2):235--292.

\bibitem[{Bertsimas \protect\BIBand{} Sim(2004)}]{bertsimas2004price}
Bertsimas D, Sim M (2004) The price of robustness. \emph{Oper. Res.} 52(1):35--53.

\bibitem[{Bodnar et~al.(2019)Bodnar, Okhrin, \protect\BIBand{} Parolya}]{bodnar2019optimal}
Bodnar T, Okhrin O, Parolya N (2019) Optimal shrinkage estimator for high-dimensional mean vector. \emph{J. Multivariate Anal.} 170:63--79.

\bibitem[{Charnes \protect\BIBand{} Cooper(1959)}]{charnes1959chance}
Charnes A, Cooper WW (1959) Chance-constrained programming. \emph{Management Sci.} 6(1):73--79.

\bibitem[{Chernozhukov et~al.(2018)Chernozhukov, Chetverikov, Demirer, Duflo, Hansen, Newey, \protect\BIBand{} Robins}]{chernozhukov2018double}
Chernozhukov V, Chetverikov D, Demirer M, Duflo E, Hansen C, Newey W, Robins J (2018) Double/debiased machine learning for treatment and structural parameters. \emph{Econom. J.} 21(1):C1--C68.

\bibitem[{Dantzig(1955)}]{dantzig1955linear}
Dantzig GB (1955) Linear programming under uncertainty. \emph{Management Sci.} 1(3-4):197--206.

\bibitem[{Davarnia \protect\BIBand{} Cornu{\'e}jols(2017)}]{davarnia2017estimation}
Davarnia D, Cornu{\'e}jols G (2017) From estimation to optimization via shrinkage. \emph{Oper. Res. Lett.} 45(6):642--646.

\bibitem[{Delage \protect\BIBand{} Ye(2010)}]{delage2010distributionally}
Delage E, Ye Y (2010) Distributionally robust optimization under moment uncertainty with application to data-driven problems. \emph{Oper. Res.} 58(3):595--612.

\bibitem[{Duchi et~al.(2021)Duchi, Glynn, \protect\BIBand{} Namkoong}]{duchi2021statistics}
Duchi JC, Glynn PW, Namkoong H (2021) Statistics of robust optimization: A generalized empirical likelihood approach. \emph{Math. Oper. Res.} 46(3):946--969.

\bibitem[{El~Balghiti et~al.(2023)El~Balghiti, Elmachtoub, Grigas, \protect\BIBand{} Tewari}]{el2023generalization}
El~Balghiti O, Elmachtoub AN, Grigas P, Tewari A (2023) Generalization bounds in the predict-then-optimize framework. \emph{Math. Oper. Res.} 48(4):2043--2065.

\bibitem[{Elmachtoub \protect\BIBand{} Grigas(2022)}]{elmachtoub2022smart}
Elmachtoub AN, Grigas P (2022) Smart ``predict, then optimize''. \emph{Management Sci.} 68(1):9--26.

\bibitem[{Gao \protect\BIBand{} Kleywegt(2023)}]{gao2023distributionally}
Gao R, Kleywegt A (2023) Distributionally robust stochastic optimization with wasserstein distance. \emph{Math. Oper. Res.} 48(2):603--655.

\bibitem[{Gupta \protect\BIBand{} Kallus(2022)}]{gupta2022data}
Gupta V, Kallus N (2022) Data pooling in stochastic optimization. \emph{Management Sci.} 68(3):1595--1615.

\bibitem[{Gupta \protect\BIBand{} Rusmevichientong(2021)}]{gupta2021small}
Gupta V, Rusmevichientong P (2021) Small-data, large-scale linear optimization with uncertain objectives. \emph{Management Sci.} 67(1):220--241.

\bibitem[{He \protect\BIBand{} Lam(2026)}]{he2026higher}
He S, Lam H (2026) Higher-order expansion and bartlett correctability of distributionally robust optimization. \emph{Math. Oper. Res.} 51(2):1538--1584.

\bibitem[{Hong et~al.(2021)Hong, Huang, \protect\BIBand{} Lam}]{hong2021learning}
Hong LJ, Huang Z, Lam H (2021) Learning-based robust optimization: Procedures and statistical guarantees. \emph{Management Sci.} 67(6):3447--3467.

\bibitem[{Huang et~al.(2026)Huang, Parolya, \protect\BIBand{} van Essen}]{huang2026linear}
Huang N, Parolya N, van Essen T (2026) Linear quasi-shrinkage for high-dimensional optimization with linear constraints. \emph{arXiv preprint arXiv:2402.18666v3} .

\bibitem[{Ledoit \protect\BIBand{} Wolf(2003)}]{ledoit2003improved}
Ledoit O, Wolf M (2003) Improved estimation of the covariance matrix of stock returns with an application to portfolio selection. \emph{Journal of Empirical Finance} 10(5):603--621.

\bibitem[{Ledoit \protect\BIBand{} Wolf(2004)}]{ledoit2004well}
Ledoit O, Wolf M (2004) A well-conditioned estimator for large-dimensional covariance matrices. \emph{J. Multivariate Anal.} 88(2):365--411.

\bibitem[{Newey \protect\BIBand{} Robins(2018)}]{newey2018cross}
Newey WK, Robins JR (2018) Cross-fitting and fast remainder rates for semiparametric estimation. \emph{arXiv preprint arXiv:1801.09138} .

\bibitem[{Rahimian \protect\BIBand{} Mehrotra(2022)}]{rahimian2022distributionally}
Rahimian H, Mehrotra S (2022) Frameworks and results in distributionally robust optimization. \emph{Open Journal of Mathematical Optimization} 3(4):1--85.

\bibitem[{Rosenthal(1970)}]{rosenthal1970subspaces}
Rosenthal HP (1970) On the subspaces of ${L}^p(p>2$) spanned by sequences of independent random variables. \emph{Israel Journal of Mathematics} 8(3):273--303.

\bibitem[{Ruhe(1970)}]{ruhe1970}
Ruhe A (1970) Perturbation bounds for means of eigenvalues and invariant subspaces. \emph{BIT Numerical Mathematics} 10:343--354.

\bibitem[{Shapiro et~al.(2021)Shapiro, Dentcheva, \protect\BIBand{} Ruszczynski}]{shapiro2021lectures}
Shapiro A, Dentcheva D, Ruszczynski A (2021) \emph{Lectures on stochastic programming: modeling and theory} (SIAM).

\bibitem[{Shiryaev(2016)}]{shiryaev2016probability}
Shiryaev AN (2016) \emph{Probability-1}, volume~95 (Springer).

\bibitem[{Xu et~al.(2012)Xu, Caramanis, \protect\BIBand{} Mannor}]{xu2012distributional}
Xu H, Caramanis C, Mannor S (2012) A distributional interpretation of robust optimization. \emph{Math. Oper. Res.} 37(1):95--110.

\bibitem[{Xu et~al.(2016)Xu, Caramanis, \protect\BIBand{} Mannor}]{xu2016statistical}
Xu H, Caramanis C, Mannor S (2016) Statistical optimization in high dimensions. \emph{Oper. Res.} 64(4):958--979.

\end{thebibliography}
\newpage
\section*{Appendix}
\appendix
\renewcommand{\thesection}{\Alph{section}.\arabic{section}}
\begin{appendix}
\section{Proofs}\label{app:proofs}
\begin{proof}[The proof of Lemma \ref{le:trace PS to power k}] 
 For any $k\geq 1$, by Ruhe's trace inequality (see, e.g., \cite{ruhe1970}),
 \begin{equation*}
\mathrm{tr}\left(\left(\bP\bS\right)^k\right) =   \mathrm{tr}\left(\left(\bS^{1/2}\bP\bS^{1/2}\right)^k\right) \leq \lambda_{\max}\left(\left(\bS^{1/2}\bP\bS^{1/2}\right)^{k-1}\right) \mathrm{tr}\left(\bS^{1/2}\bP\bS^{1/2}\right)
\end{equation*}
and
\begin{equation}
    \mathrm{tr}\left(\bS^{1/2}\bP\bS^{1/2}\right) = \mathrm{tr}\left(\bP\bS\right) \leq \lambda_{\max}\left(\bP\right)\mathrm{tr}\left(\bS\right) = \mathrm{tr}\left(\bS\right)\!.
\end{equation}
Note that  $\bS^{1/2}\bP\bS^{1/2}$ is a positive semi-definite matrix. Thus,
\begin{equation}
 \begin{aligned}   \lambda_{\max}\left(\left(\bS^{1/2}\bP\bS^{1/2}\right)^{k-1}\right) = \lambda^{k-1}_{\max}\left(\bS^{1/2}\bP\bS^{1/2}\right) &\overset{(a)}{\leq} \lambda^{k-1}_{\max}\left(\bS^{1/2}\bI\bS^{1/2}\right) \\
 &= \lambda^{k-1}_{\max}\left(\bS\right) = O(1),
 \end{aligned}
\end{equation}
where inequality $(a)$ is due to $\bP =\bI  - \bv\bv^\top$ and the final bound follows from Assumption
\eqref{ass:bounded eigenvalue of covariance matrix}
for each fixed $k\geq 1$. Therefore, \eqref{eq:trace PS to power k} holds.  
\end{proof}

\vspace{2em}
\begin{proof}[The proof of Lemma \ref{lemma:trace PSigma order}]
Since $
\bP=\bI-\bv\bv^\top$ with 
$
\|\bv\|=1$, we have
\begin{equation}
\begin{aligned}
\mathrm{tr}\left(\bP\bS\right)=
\mathrm{tr}\left(\bS\right)
-
\mathrm{tr}\left(\bv\bv^\top\bS\right)=
\mathrm{tr}\left(\bS\right)
-
\bv^\top\bS\bv.
\end{aligned}
\end{equation}
Note that
\[
 m \lambda_{\min}\left(\bS\right) \leq \mathrm{tr}\left(\bS\right) \leq  m \lambda_{\max}\left(\bS\right).
\]
Thus, Assumption \eqref{ass:bounded eigenvalue of covariance matrix} implies that $ \mathrm{tr}\left(\bS\right) =  \Theta(m)$. Furthermore, since $\|\bv\| =1$, 
\[
 \lambda_{\min}\left(\bS\right) \leq  \bv^\top\bS\bv
\leq
\lambda_{\max}\left(\bS\right),
\]
and hence $\bv^\top\bS\bv = O(1)$. Consequently, \eqref{eq:tracePS=Theta(m)} holds.
\end{proof}

\vspace{2em}

\begin{proof}[The proof of Remark \ref{rem:bonafide for linear dependence}]
In Scenario $1$, rewriting the formula  $\alpha_m^* =\frac{\bx^\top\bbA^\top\bA\bx}{\bx^\top\bbA^\top\bbA\bx}$ using $\bby$ and $\by$ defined in \eqref{eq:y_ybar_v_def}, we have that
$$\alpha_m^* = \frac{\bby^\top\by}{\bby^\top\bby} = 1- \frac{\bby^\top\bby - \bby^\top\by}{\bby^\top\bby}, 
$$
where 
\begin{equation}\label{eq:bbybby-bbyby}  
\bby^\top\bby - \bby^\top\by = \frac{1}{n}\left(\bS^{1/2}\bd\xi_m\right)^\top\left(\bS^{1/2}\bd\xi_m\right) +  \frac{1}{\sqrt{n}}  \by^\top\left(\bS^{1/2}\bd\xi_m\right).
\end{equation}
The only difference between \eqref{eq:bbybby-bbyby} and \eqref{eq:Delta} is that $\bP$ in the latter is replaced by the identity matrix. The arguments establishing the consistency of
$\widehat{\alpha}_m^*$ in
Subsection \ref{sec:bonafide estimators}
therefore apply with $\bP$ replaced by the identity matrix. Thus, we have 
$$\alpha_m^* \overset{a.e.}{\sim} \hat{\alpha}_m^*: = 1 - \frac{\frac1n\mathrm{tr}\left(\mathbf{S}_m\right)}{\bby^\top\bby} = 1 - \frac{\frac1n\|\bx\|^2\mathrm{tr}\left(\mathbf{S}_m\right)}{\bx^\top \bbA^\top \bbA\bx} \leq 1.$$ 

Similarly, in Scenario $2$,

$$\mathbf{A}_m^*\bx =  \beta_m^* \bU\bx =  \frac{\bx^\top\bU^\top\bA\bx}{\bx^\top\bU^\top\bU\bx} \bU\bx = \|\bx\|\left( \frac1{\sqrt{m}}\bv^\top \by\right)\left(\sqrt{m}\bv\right),$$ 
where
$$\frac1{\sqrt{m}}\left(\bv^\top \by\right) \overset{a.e.}{\sim}  \frac1{\sqrt{m}}\left(\bv^\top \bby\right)$$
according to Theorem \ref{th:vy convergence}.
Thus, 
$$\hat{\mathbf{A}}_m^*\bx :=\|\bx\|\left(\left(\bv^\top \bby\right)\bv\right) = \frac{\bx^\top\bU^\top\bbA\bx}{\bx^\top\bU^\top\bU\bx} \bU\bx,$$
where $\hat{\beta}_m^* : = \frac{\bx^\top\bU^\top\bbA\bx}{\bx^\top\bU^\top\bU\bx} = 0$ since $\bbA\bx = \mathbf{0}$.
\end{proof}

\section{Tables and figures}\label{app:figures}

\begin{table}[htbp]
    \centering

    \begin{tabular}{cccc}
        \toprule
        $m/p$ & Dimension pair $(m,p)$
            & Samples retained & Percentage retained \\
        \midrule
        \multirow{4}{*}{$0.2$}
            & $(40,200)$  & 50 & 100\% \\
            & $(60,300)$  & 50 & 100\% \\
            & $(80,400)$  & 37 & 74\%  \\
            & $(100,500)$ & 23 & 46\%  \\
        \midrule
        \multirow{4}{*}{$0.5$}
            & $(50,100)$  & 49 & 98\% \\
            & $(75,150)$  & 49 & 98\% \\
            & $(100,200)$ & 48 & 96\% \\
            & $(125,250)$ & 49 & 98\% \\
        \midrule
        \multirow{4}{*}{$1$}
            & $(50,50)$   & 50 & 100\% \\
            & $(100,100)$ & 49 & 98\%  \\
            & $(150,150)$ & 29 & 58\%  \\
            & $(200,200)$ & 19 & 38\%  \\
        \midrule
        \multirow{4}{*}{$1.5$}
            & $(75,50)$   & 50 & 100\% \\
            & $(150,100)$ & 50 & 100\% \\
            & $(225,150)$ & 26 & 52\%  \\
            & $(300,200)$ & 20 & 40\%  \\
        \bottomrule
    \end{tabular}
    \caption{Number and percentage of samples retained for integer case at fixed ratios $m/p$}
      \label{tab:retained_samples}
\end{table}

\begin{figure}[!ht]
 \centering
\includegraphics[width=0.8\textwidth, height =10cm]{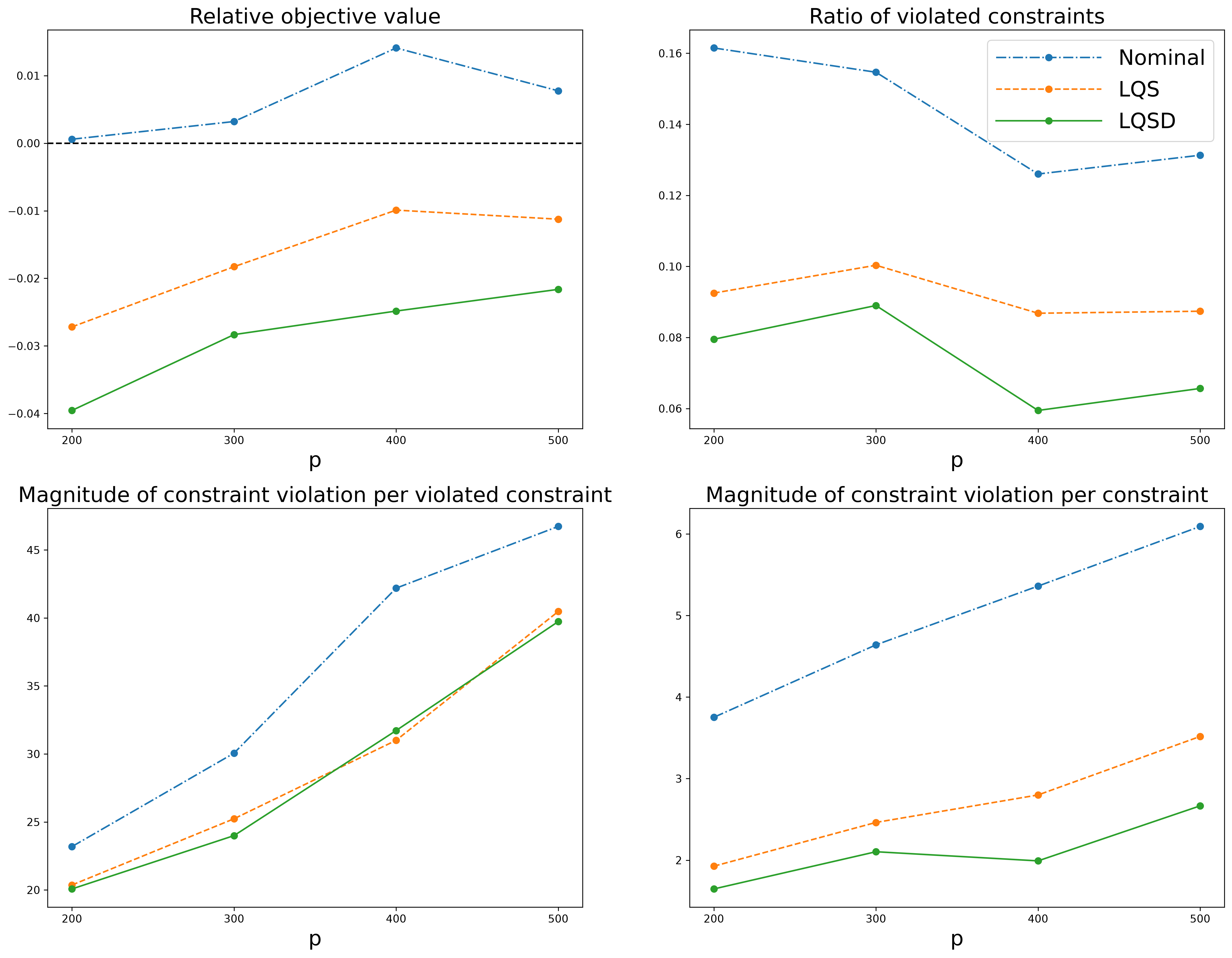}
\caption{Performance, $\mathbf{X} =\{0,1,2,\dots\}^p$, $m/p=0.2$}
\label{fig:int_dis_uni_s2_c02}

\end{figure}

\begin{figure}[!ht]
 \centering
\includegraphics[width=0.8\textwidth, height =10cm]{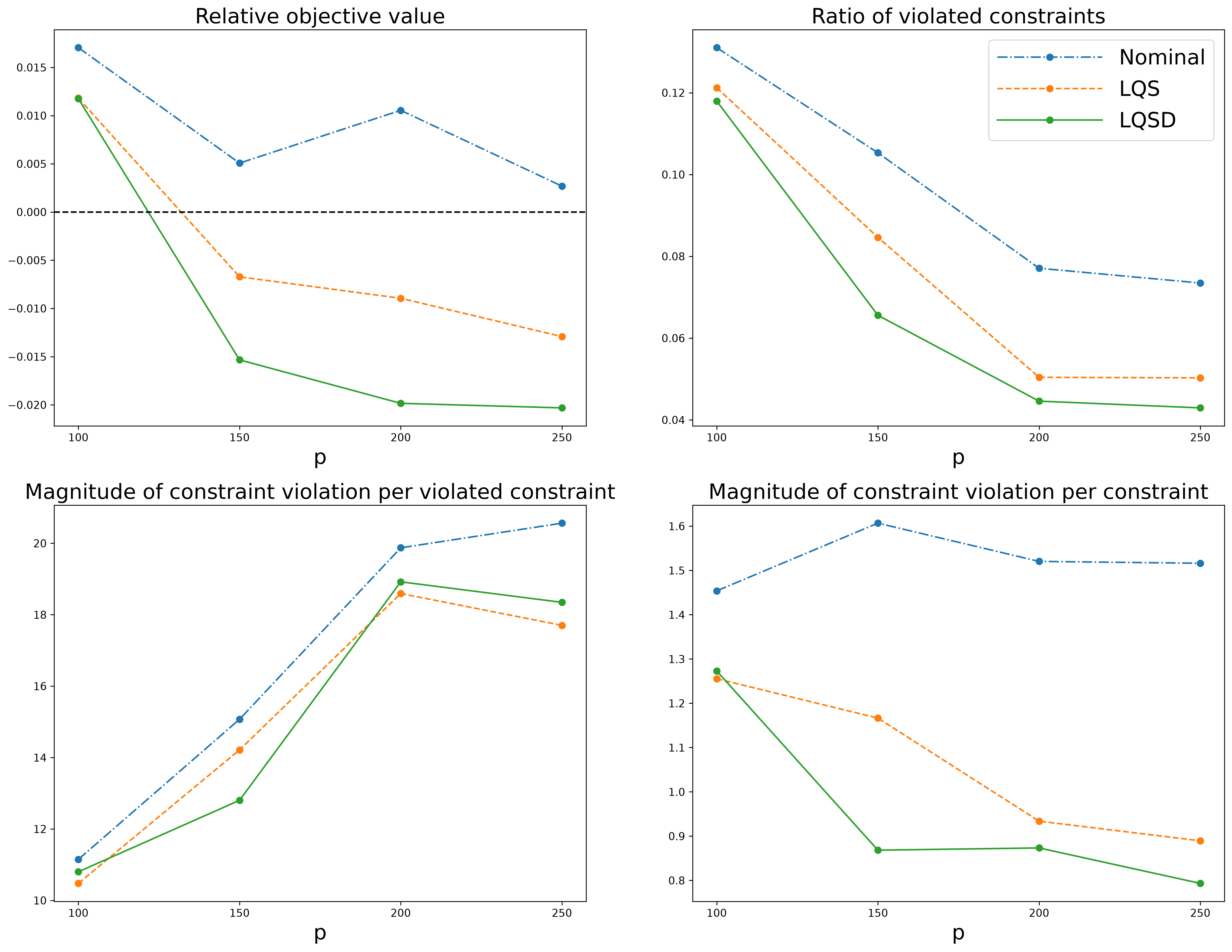}
\caption{Performance, $\mathbf{X} =\{0,1,2,\dots\}^p$, $m/p=0.5$}
\label{fig:int_dis_uni_s2_c05}
\end{figure}

\begin{figure}[!ht]
 \centering
\includegraphics[width=0.8\textwidth, height =10cm]{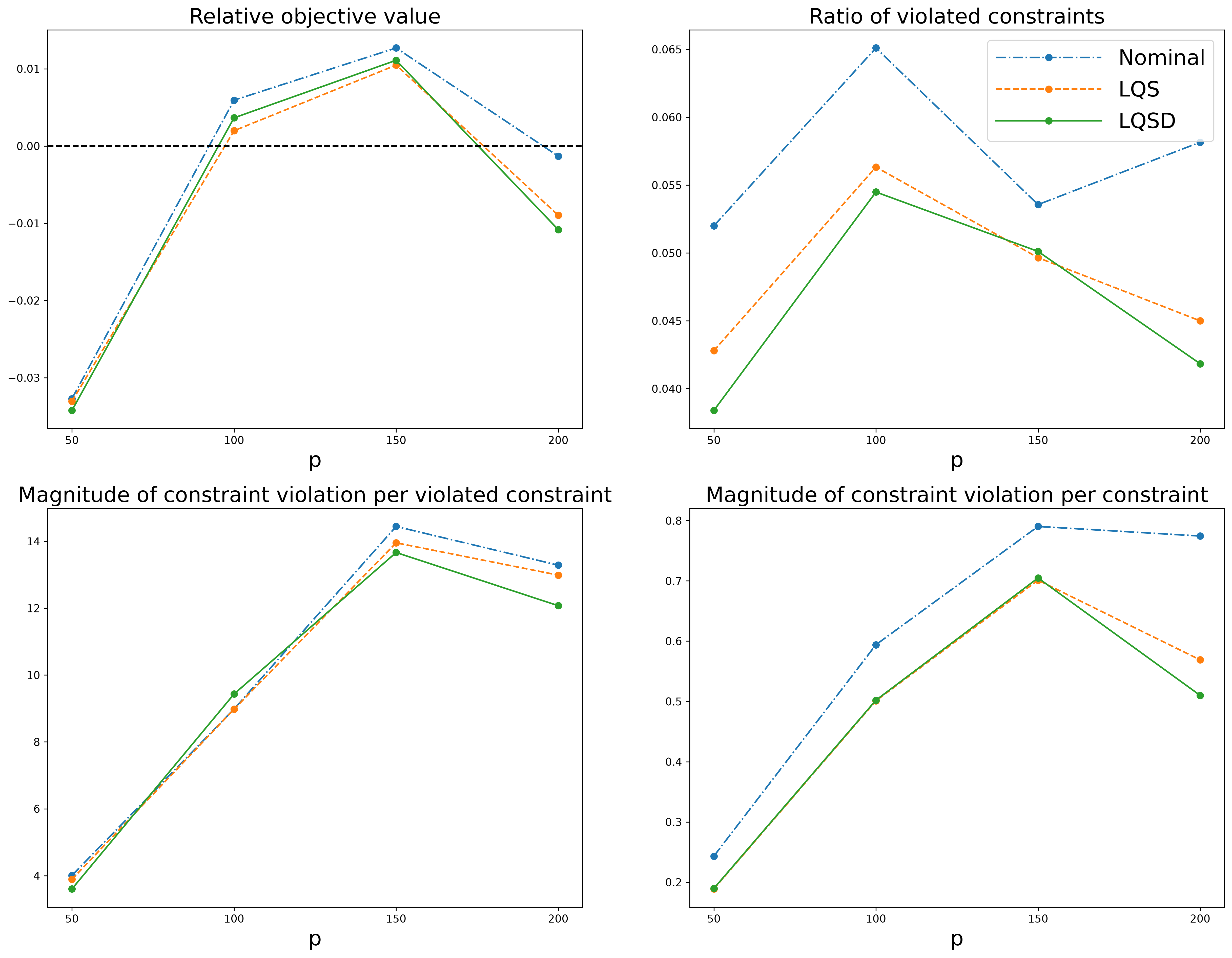}
\caption{Performance, $\mathbf{X} =\{0,1,2,\dots\}^p$, $m/p=1$}
\label{fig:int_dis_uni_s2_c1}
\end{figure}

\begin{figure}[!ht]
 \centering
\includegraphics[width=0.8\textwidth, height =10cm]{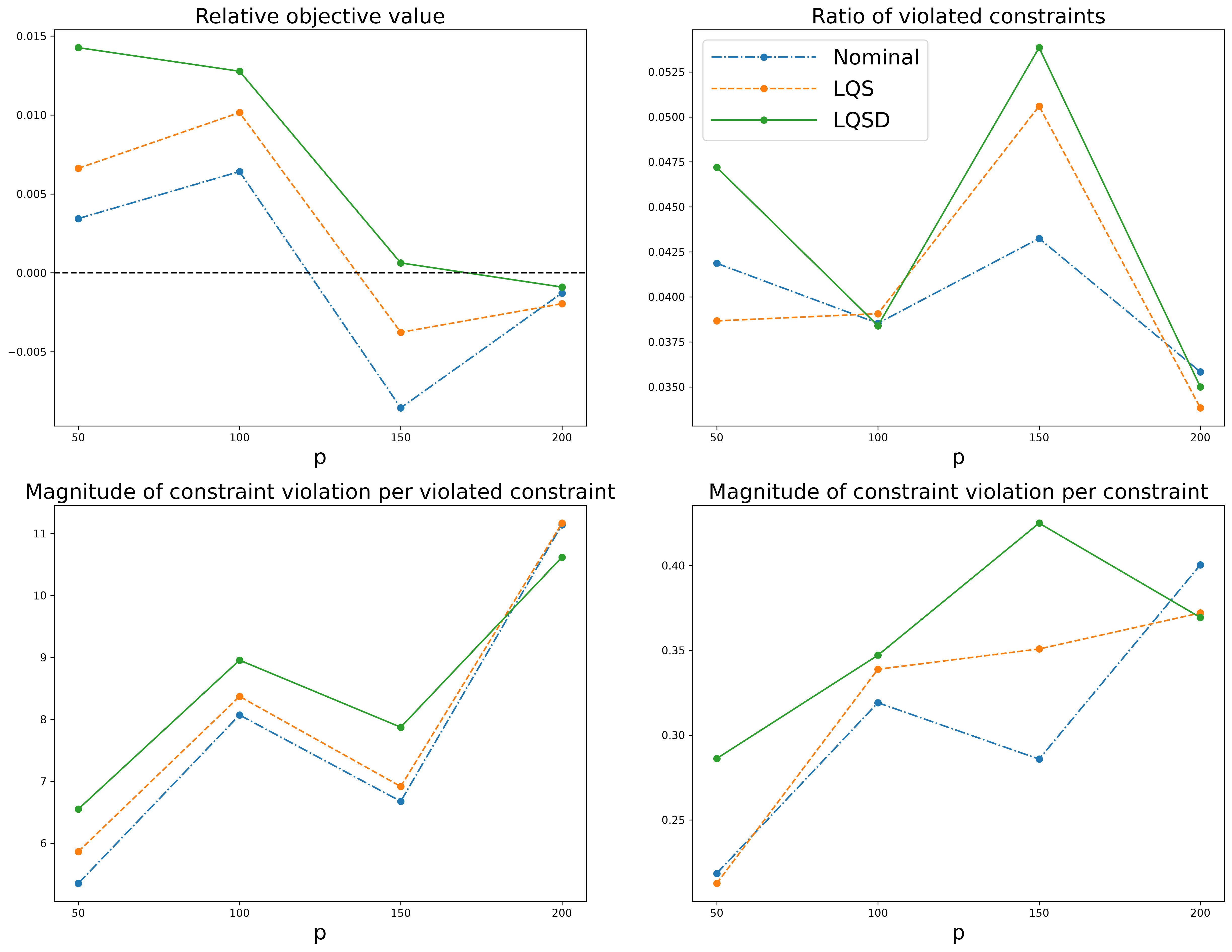}
\caption{Performance, $\mathbf{X} =\{0,1,2,\dots\}^p$, $m/p=1.5$}
\label{fig:int_dis_uni_s2_c15}
\end{figure}

\begin{figure}[!ht]
 \centering
\includegraphics[width=0.8\textwidth, height =10cm]{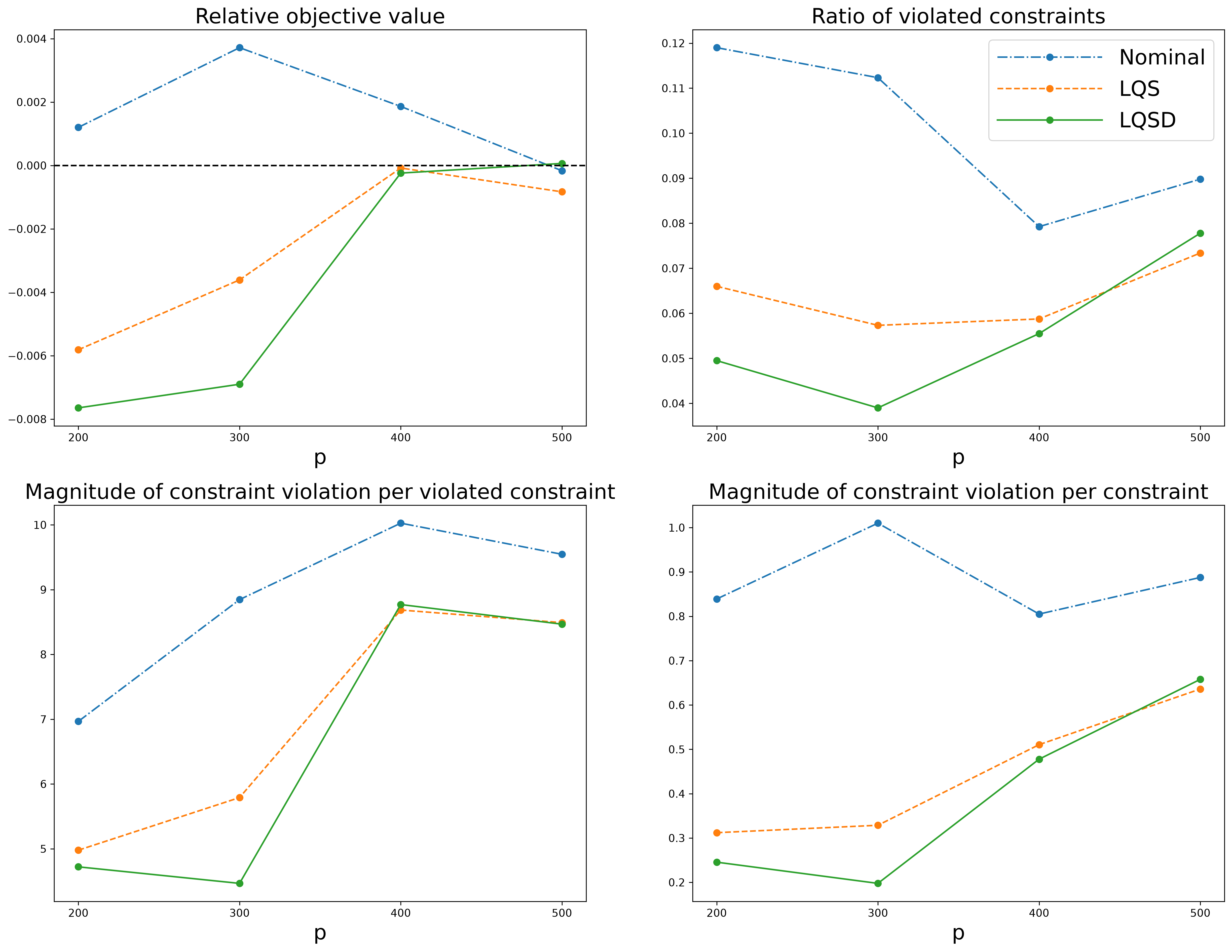}
\caption{Performance, $\mathbf{X} =\{0,1\}^p$, $m/p=0.2$}
\label{fig:bi_dis_uni_s2_c02}
\end{figure}

\begin{figure}[!ht]
 \centering
\includegraphics[width=0.8\textwidth, height =10cm]{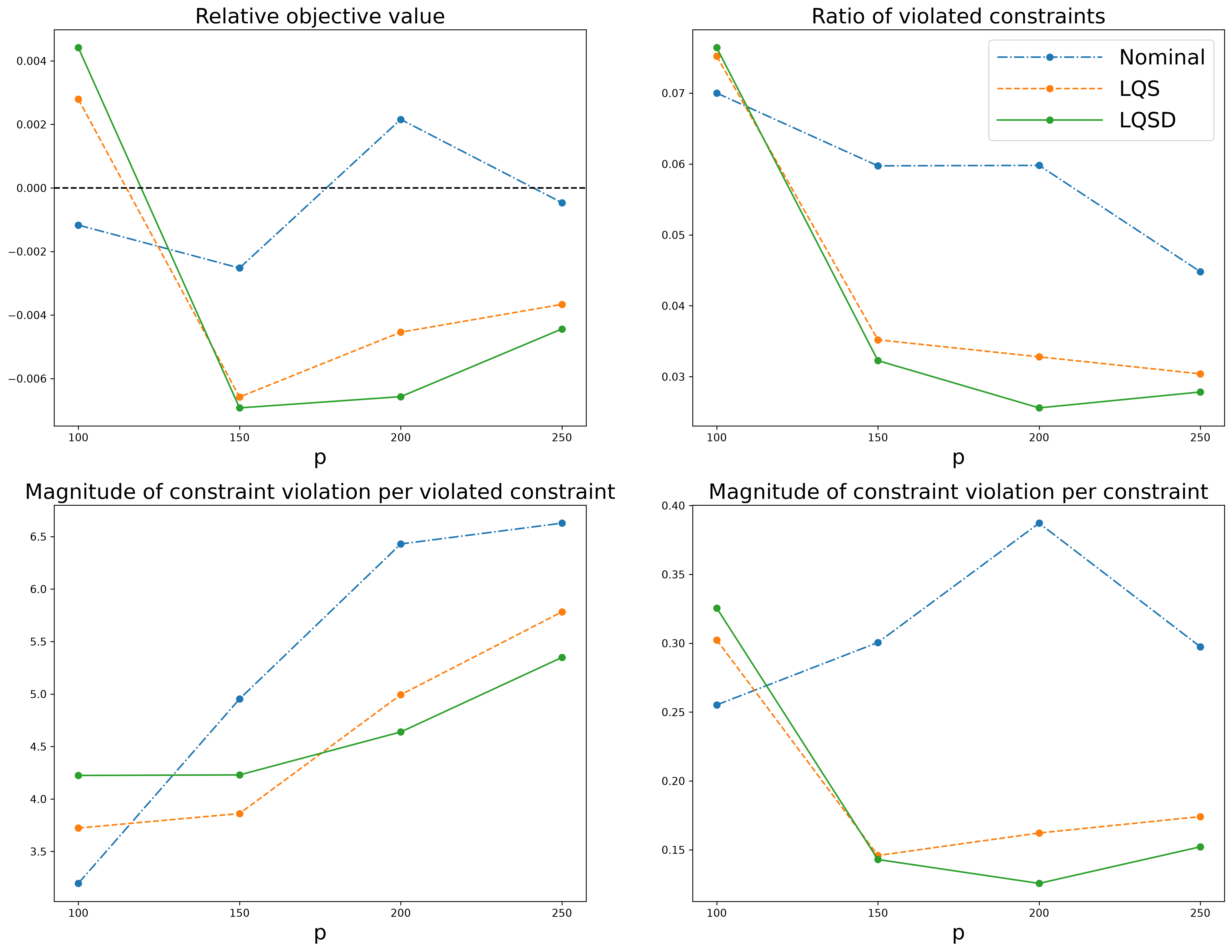}
\caption{Performance, $\mathbf{X} =\{0,1\}^p$, $m/p=0.5$}
\label{fig:bi_dis_uni_s2_c05}
\end{figure}

\begin{figure}[!ht]
 \centering
\includegraphics[width=0.8\textwidth, height =10cm]{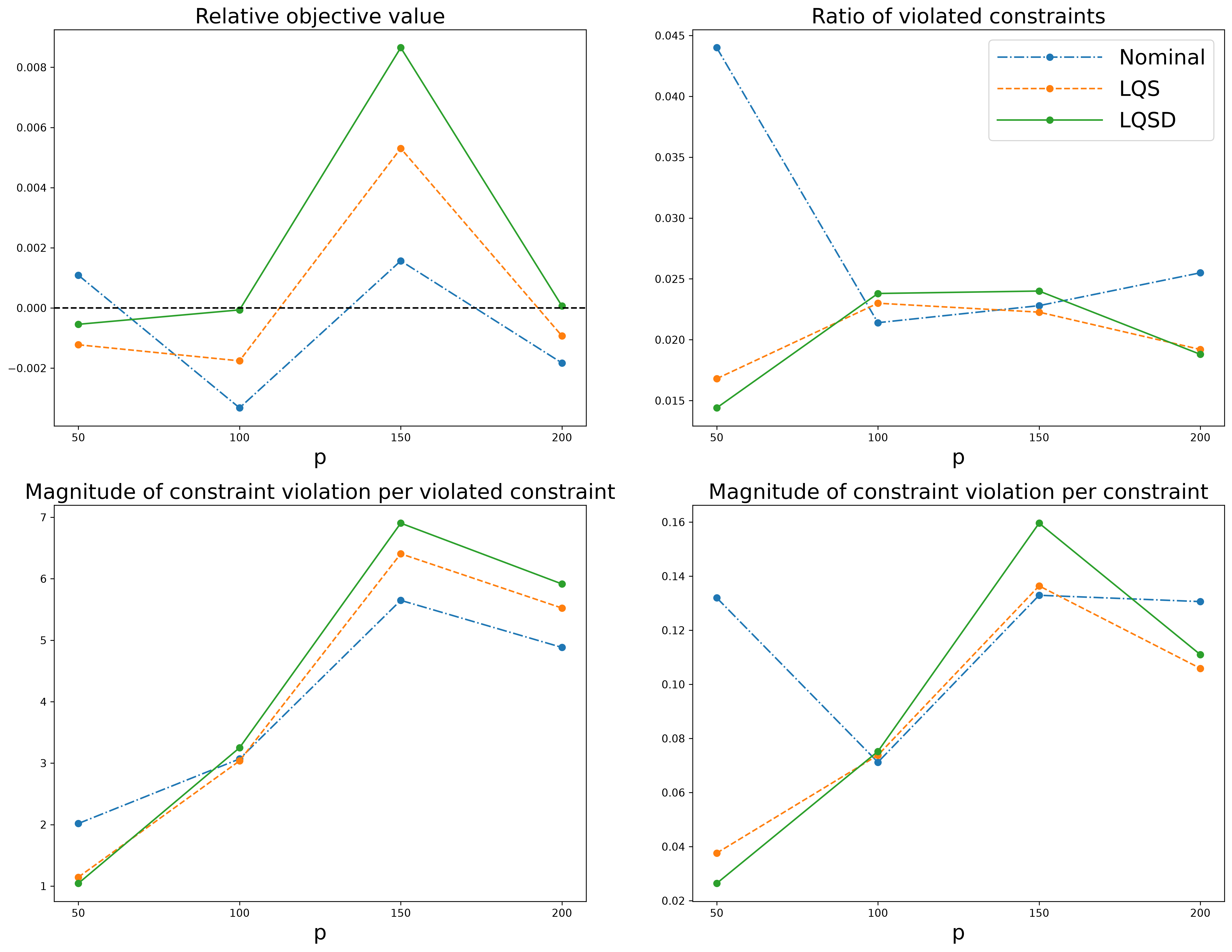}
\caption{Performance, $\mathbf{X} =\{0,1\}^p$, $m/p=1$}
\label{fig:bi_dis_uni_s2_c1}
\end{figure}
\begin{figure}[!ht]
 \centering
\includegraphics[width=0.8\textwidth, height =10cm]{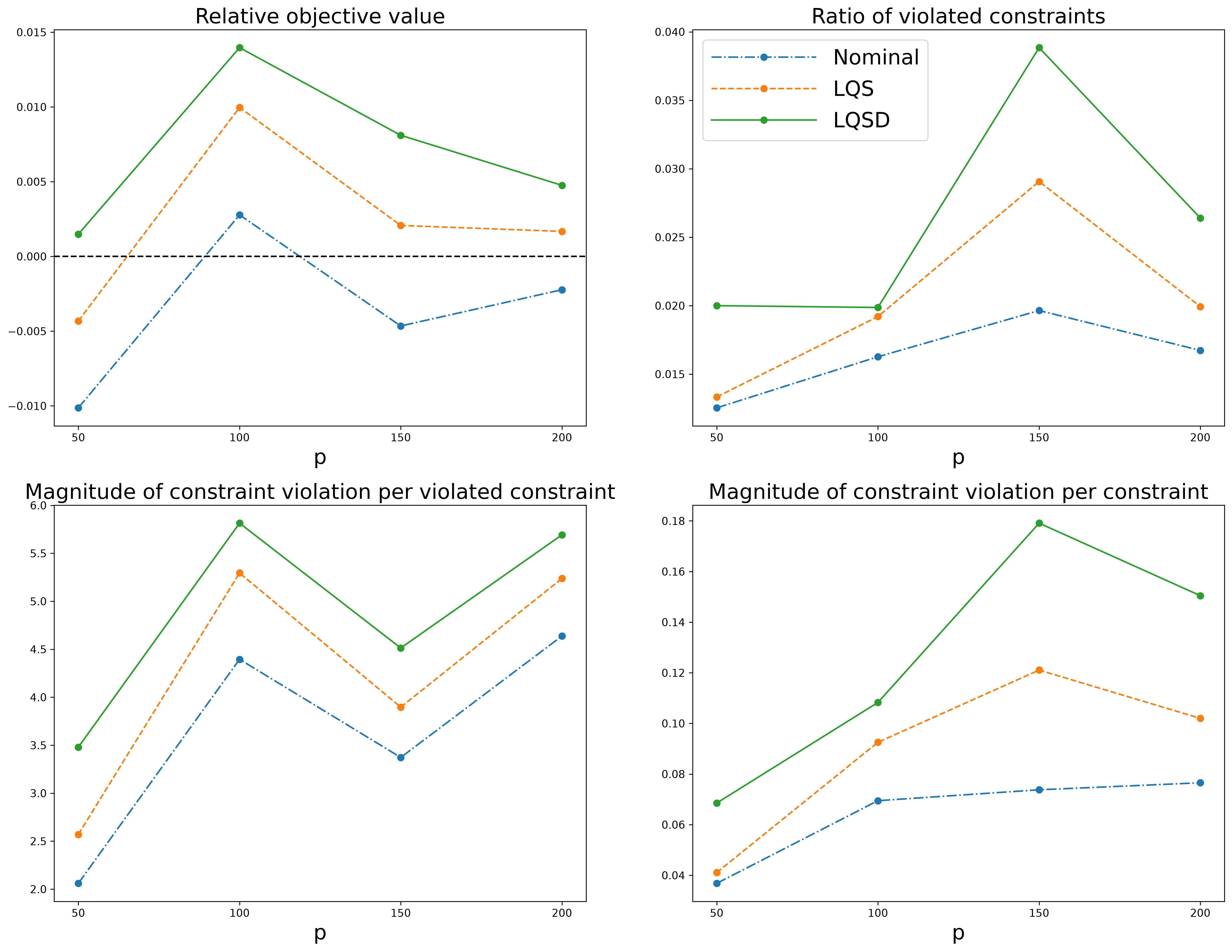}
\caption{Performance, $\mathbf{X} =\{0,1\}^p$, $m/p=1.5$}
\label{fig:bi_dis_uni_s2_c15}
\end{figure}

\begin{table}[htbp]
    \centering

    \begin{tabular}{cccc}
        \toprule
        $p$ & LQS & LQSD & Standard deviation \\
            & $\hat{\alpha}_m^*$ & $\hat{\alpha}_m^*$ & of LQSD $\hat{\alpha}_m^*$ across splits \\
        \midrule
        100  &  0.7438 & 0.5792 & 0.018    \\
        300  &  0.7441 & 0.5843 & 0.020 \\
        500  &0.7441 & 0.5745 & 0.021   \\
        700  &0.7445 &  0.5753 &  0.020 \\
        900  & 0.7444 &  0.5884 & 0.023 \\
        1100 & 0.7444 & 0.5818 & 0.022 \\
        1300 & 0.7444 & 0.5757  & 0.022  \\
        1500 & 0.7445 & 0.5844 & 0.019  \\
        \bottomrule
    \end{tabular}
     \caption{Average shrinkage coefficients for continuous case with $m=500$.}
      \label{tab:con_alpha_comparison}
\end{table}

\begin{table}[htbp]
    \centering
    
    \begin{tabular}{cccc}
        \toprule
        $p$ & LQS & LQSD & Standard deviation \\
            & $\hat{\alpha}_m^*$ & $\hat{\alpha}_m^*$ & of LQSD $\hat{\alpha}_m^*$ across splits \\
        \midrule
        50  &    0.7459 &  0.5815   &        0.0484      \\
        100  & 0.7457 & 0.5883 & 0.0428\\
        150  &0.7431  &0.5694 &  0.0485    \\
        200  &0.7434 & 0.5866 & 0.0447  \\
        250  & 0.7426 & 0.5636 & 0.0495  \\
        300 & 0.7426 & 0.5768  & 0.0489  \\
        \bottomrule
    \end{tabular}
   \caption{Average shrinkage coefficients for integer case with $m=100$.}
   \label{tab:int_alpha_comparison}
\end{table}

\begin{table}[htbp]
    \centering
   
    \begin{tabular}{cccc}
        \toprule
        $p$ & LQS & LQSD & Standard deviation \\
            & $\hat{\alpha}_m^*$ & $\hat{\alpha}_m^*$ & of LQSD $\hat{\alpha}_m^*$ across splits \\
        \midrule
        50  &   0.7459 & 0.5792 &          0.0379     \\
        100  & 0.7457 & 0.5671 & 0.0386 \\
        150  &0.7431 & 0.5927 & 0.0371   \\
        200  &0.7434 & 0.5991 & 0.0402 \\
        250  & 0.7437 & 0.5590 & 0.0427 \\
        300 & 0.7428 & 0.5539  & 0.0465 \\
        \bottomrule
    \end{tabular}
  \caption{Average shrinkage coefficients for binary case with $m=100$.}
   \label{tab:bi_alpha_comparison}
\end{table}

\end{appendix}

\end{document}